\documentclass[pdflatex,sn-mathphys-num]{sn-jnl}

\usepackage{graphicx}
\usepackage{capt-of}%
\usepackage{multirow}%
\usepackage{amsmath,amssymb,amsfonts}%
\usepackage{amsthm}%
\usepackage[title]{appendix}%
\usepackage{xcolor}%
\usepackage{textcomp}%
\usepackage{manyfoot}%
\usepackage{booktabs}%
\usepackage{placeins}
\usepackage{algorithm}%
\usepackage{algorithmicx}%
\usepackage{algpseudocode}%
\usepackage{listings}%
\theoremstyle{thmstyleone}
\newtheorem{theorem}{Theorem}[section]
\newtheorem{lemma}[theorem]{Lemma}%

\theoremstyle{thmstyletwo}%
\newtheorem{remark}[theorem]{Remark}%

\theoremstyle{thmstylethree}%
\newtheorem{definition}[theorem]{Definition}%
\newtheorem{assumption}[theorem]{Assumption}%

\numberwithin{equation}{section}%

\newcommand{\Th}{\mathcal{T}_h}
\renewcommand{\TH}{\mathcal{T}_H}
\newcommand{\TG}{\mathcal{T}_H^{\Gamma}}
\newcommand{\Minv}{M^{-1}}
\newcommand{\rang}{\operatorname{range}}
\newcommand{\krn}{\operatorname{ker}}
\newcommand{\spn}{\operatorname{span}}
\newcommand{\dist}{\operatorname{dist}}

\newcommand{\Hhalf}{H^{1/2}_{00}}
\newcommand{\Nh}{\mathcal{N}_h}
\newcommand{\CR}{\mathrm{CR}}

\begin{document}

\title[A Dirichlet--Neumann Preconditioner for Finite Element Discretizations of Elliptic Problems with Highly Discontinuous Coefficients]{A Dirichlet--Neumann Preconditioner for Finite Element Discretizations of Elliptic Problems with Highly Discontinuous Coefficients}

\author[1]{\fnm{Qigang} \sur{Liang}}\email{qigang\_liang@tongji.edu.cn}
\author[2]{\fnm{Chupeng} \sur{Ma}}\email{chupeng.ma@gbu.edu.cn}
\author[1]{\fnm{Zhiwen} \sur{Wu}}\email{wuzhiwen@tongji.edu.cn}
\author*[1]{\fnm{Xuejun} \sur{Xu}}\email{xuxj@tongji.edu.cn}

\affil[1]{\orgdiv{School of Mathematical Sciences}, \orgname{Tongji University}, \orgaddress{\city{Shanghai} \postcode{200092},
\country{China}} and \orgdiv{Key Laboratory of Intelligent Computing and Applications (Tongji University)}, \orgname{Ministry of Education}}

\affil[2]{\orgdiv{School of Sciences}, \orgname{Great Bay University}, \orgaddress{\city{Dongguan} \postcode{523000}, \country{China}}}

\abstract{
We propose and analyze a two-level Dirichlet--Neumann preconditioner
for conforming $P_1$ and Crouzeix--Raviart discretizations of scalar elliptic equations with highly discontinuous coefficients.
On a uniform square coarse mesh, cells containing high coefficient values are colored black and the remaining cells red.
The method combines Neumann solves on connected black components with a novel coarse space based on interface averages for individual black cells adjoining the interface.
The coarse functions are constructed through compatible Neumann problems, without local eigenvalue problems.
For coefficients constant on each coarse cell, we establish the condition-number bound $1+C\varepsilon(1+\log(H/h))^2$,
where $H$ and $h$ denote the coarse and fine mesh sizes, and $\varepsilon\leq1$ is the ratio of the largest red-cell coefficient to the smallest black-cell coefficient.
Thus, for fixed $H/h$, the condition number approaches one as $\varepsilon\to0$, so the preconditioner benefits from large jumps of the coefficient.
This extends earlier checkerboard results to arbitrary red--black arrangements within a unified framework for both discretizations.
For coefficients varying within coarse cells, the same method satisfies the contrast-independent bound $C(1+\log(H/h))^2$.
In both cases, $C$ is independent of the mesh sizes, the coefficient, and the number, shapes, and diameters of the black components.
Numerical experiments support these estimates.
In particular, in the resolved case, the preconditioned conjugate gradient method converges in two iterations at the largest contrast tested.
}




\maketitle

\begingroup
\color{black}
\section{Introduction}\label{sec:intro}

Scalar elliptic equations with highly discontinuous coefficients arise in various applications, such as porous media flow and heat conduction in composite materials.
Their finite element discretizations lead to linear systems that are challenging to solve when fine spatial scales and large coefficient jumps occur simultaneously.
In particular, the condition numbers of the resulting system matrices can grow linearly with the coefficient contrast (the ratio of the largest to the smallest coefficient value).
Two-level domain decomposition methods (DDMs) address this difficulty by combining subdomain solves with a coarse correction that transfers information across the domain.
The choice of coarse space is central to obtaining condition-number bounds that are robust with respect to mesh parameters and coefficient contrast.

Extensive work has been devoted to designing coefficient-robust coarse spaces for DDMs.
Below we give a brief overview of related studies, without attempting to be exhaustive.
When coefficient jumps are resolved by the subdomain partition, standard coarse spaces can provide coefficient-robust convergence.
For overlapping Schwarz methods, Dryja, Sarkis and Widlund~\cite{DryjaSarkisWidlund1996} analyzed continuous piecewise-linear coarse spaces under quasi-monotonicity assumptions,
and Sarkis~\cite{Sarkis1997} developed face-based and weighted Neumann--Neumann spaces for nonconforming elements.
Dohrmann, Klawonn and Widlund~\cite{DohrmannKlawonnWidlund2008} analyzed an energy-minimizing coarse space for overlapping Schwarz methods on less regular planar subdomains.
In nonoverlapping methods, balancing domain decomposition (BDD) constructs a coarse space from weighted local Neumann nullspaces \cite{Mandel1993,MandelBrezina1996}, 
while balancing domain decomposition by constraints (BDDC) uses energy-minimizing coarse functions with prescribed corner values or interface averages~\cite{Dohrmann2003,MandelDohrmann2003}.
Coefficient-robust condition-number bounds for finite element tearing and interconnecting (FETI) and its dual-primal variant (FETI-DP) were established in~\cite{KlawonnWidlund2001,KWD2002}.
Appropriate coefficient scaling makes these substructuring methods robust to jumps across subdomain interfaces.

When coefficient variation is not resolved by the subdomains, operator-adapted coarse spaces are commonly used to achieve robustness, although standard piecewise-linear spaces can also be robust with sufficient local refinement near cross points and narrow gaps between high-coefficient regions~\cite{ScheichlVassilevskiZikatanov2012}.
Many of these coarse spaces use coefficient-weighted constraints or multiscale basis functions obtained by solving auxiliary local boundary value problems.
For overlapping methods, one can use a coarse space based on a multiscale finite element method~\cite{GrahamLechnerScheichl2007}
or energy-minimizing coarse spaces~\cite{VanLentScheichlGraham2009,ScheichlVassilevskiZikatanov2011}.
Other nonspectral constructions use aggregation based on strong algebraic connections~\cite{ScheichlVainikko2007}
or retain boundary nodal values and assign their average to interior nodes~\cite{DryjaSarkis2010}.
For nonoverlapping methods, classical FETI has been analyzed for suitable unresolved coefficient distributions~\cite{PechsteinScheichl2011},
while physics-based BDDC employs material-dependent partition refinement~\cite{BadiaMartinNguyen2019}
and frugal BDDC/FETI-DP uses coefficient-weighted averages to approximate adaptive constraints~\cite{HeinleinEtAl2020}. Another widely used class consists of spectral (adaptive) coarse spaces, which are effective for more general coefficient distributions and have been popular in recent years.
These coarse spaces are built by selecting eigenfunctions of carefully designed local eigenproblems according to a prescribed eigenvalue threshold. Various spectral coarse spaces have been developed for overlapping methods~\cite{GalvisEfendiev2010,GalvisEfendiev2010Reduced,EfendievGalvisLazarovWillems2012,DoleanNatafScheichlSpillane2012,SpillaneEtAl2014,HeinleinKlawonnKnepperRheinbach2019,GanderLonelandRahman2025,StrehlowMaScheichl2026} and nonoverlapping methods \cite{SpillaneRixen2013,MandelSousedik2007,KlawonnRadtkeRheinbach2015,PechsteinDohrmann2017,KimChung2015,YuDryjaSarkis2021}. A spectral Schwarz coarse space for a Crouzeix--Raviart (CR) discretization of multiscale elliptic problems was also developed in \cite{MarcinkowskiRahman2024}.
Although versatile, spectral coarse spaces incur the additional cost of solving local eigenvalue problems.

The approaches listed above are designed to obtain robust convergence for problems with highly varying coefficients.
Somewhat surprisingly, large coefficient jumps can be exploited to accelerate convergence of DDMs.
This phenomenon has been observed for optimized Robin methods with two subdomains~\cite{DuboisLui2009,GanderDubois2015}.
Liu and Xu~\cite{LiuXu2014} proved a similar result for a Robin-type preconditioner on a red--black partition.
In \cite{NaXu2022}, Na and Xu revisited the Dirichlet--Neumann, Dirichlet--Dirichlet, Neumann--Neumann and Robin--Robin methods
for a two-valued red--black checkerboard coefficient with conforming $P_1$ elements.
They found that only the Dirichlet--Neumann and Robin--Robin methods benefit from large coefficient jumps.
In particular, they proved that for the Dirichlet--Neumann method,
the condition number of the preconditioned system is bounded by $1+ C(\nu_{R}/\nu_{B}) (1+\log(H/h))^{2}$, where $0<\nu_R \le \nu_{B}$ are the two values of the coefficient.
Na~\cite{Na2026} also investigates accelerated convergence for a Robin-type method based on a Crouzeix--Raviart discretization,
restricted to a two-valued coefficient on a special red--black partition.

In this paper, we design a Dirichlet--Neumann method for finite element discretizations of the scalar elliptic equation with piecewise constant, high-contrast coefficients.
We partition the domain into squares of side length $H$ and distinguish two cases.
In the resolved case, the coefficient is constant on each coarse cell.
In the unresolved case, it varies within at least one coarse cell.
Coarse cells containing high coefficient values are colored black, and the remaining coarse cells are colored red.
The black and red cells may have arbitrary spatial arrangements.
The connected components of each color in the domain form the computational subdomains.
As in the Dirichlet--Neumann method, Neumann problems are solved only on the black components.
The preconditioner for the Schur complement system has the hybrid form of balancing domain decomposition \cite{Mandel1993} with a novel coarse space described below.

We prove that in the resolved case, the condition number of the preconditioned system is bounded by $1+ C\varepsilon (1+\log(H/h))^{2}$,
where $\varepsilon\leq1$ is the ratio of the largest red-cell coefficient to the smallest black-cell coefficient (for a two-valued coefficient, $1/\varepsilon$ is the coefficient contrast).
Therefore, for fixed $H/h$, the bound approaches one as $\varepsilon$ tends to zero.
This result extends the checkerboard setting in \cite{NaXu2022} to arbitrary red--black colorings.
For unresolved two-valued coefficients, we prove that the condition number is bounded by $C(1+\log(H/h))^{2}$, where $C$ is independent of the contrast of the coefficient.
Although Neumann problems are solved on connected black components of diameter $H_B$, our bounds depend on the cell size $H$ and are independent of component size and shape.
This is particularly relevant when $H_B/H$ is large, since increasing the component diameter does not worsen the bound for fixed $H/h$ and coefficient bounds.

The key to obtaining the favorable condition-number estimates lies in the design of the coarse space.
The basic idea is to place the coarse information at the cell scale while retaining Neumann solves on the connected black components.
The coarse space is constructed from interface averages for individual black cells.
It includes functions obtained by solving compatible Neumann problems and constants on floating components.
By combining these interface averages with a balancing correction, we can apply a Poincaré inequality on individual cells instead of on entire components.
We note that the construction of our coarse space requires no local eigenvalue problems.
Moreover, in the unresolved case, our contrast-robust estimate needs no special assumptions on the coefficient distributions that are often needed for other nonspectral approaches.

A further contribution is the unified formulation of both the preconditioner and its analysis.
The construction is given at the discrete-operator level,
and the proof relies on local stability, trace and extension properties that hold for both conforming $P_1$ and nonconforming CR elements.
Consequently, the same coarse-space principle applies to both discretizations and yields distinct coefficient-explicit bounds in the resolved and unresolved cases.
For CR discretizations, this Dirichlet--Neumann result complements existing robustness results for face-based Schwarz spaces \cite{Sarkis1997}
and FETI-DP spaces defined by primal interface constraints \cite{MR2012}.

The rest of this paper is organized as follows.
Section~\ref{sec:prelim} introduces the model problem and the Schur complement system.
Section~\ref{sec:coarse} constructs the coarse space and the preconditioner.
Section~\ref{sec:analysis} proves the condition-number bound in the resolved case and verifies the underlying assumptions for conforming $P_1$ and CR elements.
Section~\ref{sec:varying} extends the analysis to the unresolved case.
Section~\ref{sec:numerics} reports numerical experiments.
Section~\ref{sec:conclusion} gives concluding remarks.
Throughout, we write $x\lesssim y$ for $x\le Cy$ and $x\simeq y$ for $x\lesssim y\lesssim x$.
Here $C$ is independent of $H$, $h$, the coefficient, the number of black components and their diameters.
\par
\endgroup

\section{Preliminaries}\label{sec:prelim}
In this section, we first introduce the model problem in Sect.~\ref{sec:model}
and then present the discrete harmonic extension together with the corresponding Steklov--Poincar\'e operators in Sect.~\ref{sec:harmonic}.
\subsection{Model problem}\label{sec:model}

Let $\Omega\subset\mathbb{R}^2$ be a polygonal domain and $f\in L^2(\Omega)$.
We consider the following elliptic problem with highly discontinuous coefficients:
\begin{equation}\label{eq:strong}
    \left\{
    \begin{aligned}
        -\nabla\cdot(\nu\nabla u)&=f && \text{in }\Omega,\\
        u&=0 && \text{on }\partial\Omega.
    \end{aligned}
    \right.
\end{equation}

To simplify the presentation, we take $\Omega=(0,1)^2$ in this paper, but our method and its analysis can be extended to general polygonal domains.
Let $\TH$ be the partition of $\Omega$ into $N\times N$ square coarse cells $\omega$ with side length $H=1/N$.
The mesh $\Th=\{\tau\}$ is a shape-regular, quasi-uniform triangulation obtained by refining $\TH$.
Let $h<H$ denote the maximum length of a fine edge lying on a coarse cell side.
Throughout the analysis, $C$ depends only on the fixed bounds for shape regularity and quasi-uniformity.
We denote by $e$ a fine mesh edge of $\tau$.
The coefficient takes a positive constant value $\nu_\tau$ on each fine triangle $\tau\in\Th$.
In Sects.~\ref{sec:prelim}--\ref{sec:analysis}, we consider the resolved case, in which the coefficient is constant on each coarse cell $\omega$, with value $\nu_\omega$.
In Sect.~\ref{sec:varying}, we treat the unresolved case.
The cells are divided into red cells with small coefficient values and black cells with large coefficient values.
Let
\[
    \nu_R:=\max_{\omega\text{ red}}\nu_\omega,\qquad \nu_B:=\min_{\omega\text{ black}}\nu_\omega .
\]
Hence $\nu_\omega\le\nu_R$ for every red cell $\omega$ and $\nu_\omega\ge\nu_B$ for every black cell $\omega$.
We assume $\nu_R\le\nu_B$.

We discretize \eqref{eq:strong} by the conforming $P_1$ or the Crouzeix--Raviart element.
In both cases, the finite element space $V_h\subset L^2(\Omega)$ is piecewise linear on $\Th$.
The nodal set $\Nh$ consists of the mesh vertices for the conforming $P_1$ element and the edge midpoints for the Crouzeix--Raviart element.
In both cases, the degrees of freedom are the nodal values, which are constrained to vanish at nodes in $\Nh\cap\partial\Omega$.
For $x\in\Nh\setminus\partial\Omega$ we denote by $\varphi_x$ the nodal basis function at $x$.

Then we group adjacent cells of the same color into subdomains.
Two cells are adjacent when their closures share a node of $\Nh$.
A \emph{color component} is the union of a maximal set of same-colored cells that are connected through this adjacency relation.
We denote the components by $\Omega_k$ with $k\in\Lambda:=\Lambda_R\cup\Lambda_B$.
The disjoint sets $\Lambda_R$ and $\Lambda_B$ index red and black components, respectively.
Let
\[
    \Omega_R:=\bigcup_{k\in\Lambda_R}\Omega_k,\qquad
    \Omega_B:=\bigcup_{k\in\Lambda_B}\Omega_k .
\]

The energy bilinear forms on the components and on $\Omega$ are
\[
    a_k(u,v):=\sum_{\tau\subset\Omega_k}\nu_\tau\!\int_\tau\nabla u\cdot\nabla v ,
    \qquad
    a_h(u,v):=\sum_{k\in\Lambda}a_k(u,v) .
\]
With these forms, the discrete problem is to find $u_h\in V_h$ such that
\begin{equation}\label{eq:discrete-problem}
    a_h(u_h,v_h)=(f,v_h)\qquad\forall v_h\in V_h .
\end{equation}

Next we introduce the scaled norms used in the analysis.
On a union $D$ of triangles of $\Th$, we use the broken $H^1$ seminorm and the $L^2$ norm
\[
    |v|_{h,D}^2:=\sum_{\tau\subset D}\int_\tau|\nabla v|^2,\qquad
    \|v\|_{0,D}:=\|v\|_{L^2(D)} .
\]

On a side $\mathcal E\subset\partial\omega$ of a cell, we use the seminorm and the norm 
\[
    |v|_{H^{1/2}(\mathcal E)}^2
    :=\int_{\mathcal E}\!\!\int_{\mathcal E}\frac{(v(x)-v(y))^2}{|x-y|^2}\,dx\,dy ,
    \qquad
    \|v\|_{H^{1/2}(\mathcal E)}^2
    :=|v|_{H^{1/2}(\mathcal E)}^2+\frac{1}{|\mathcal E|}\,\|v\|_{L^2(\mathcal E)}^2 .
\]
Let $\tilde v$ denote the extension of $v$ by zero to $\partial\omega$.
The functions whose zero extension $\tilde v$ belongs to $H^{1/2}(\partial\omega)$ form the space
\[
    \Hhalf(\mathcal E):=\bigl\{v\in H^{1/2}(\mathcal E):\
    \tilde v\in H^{1/2}(\partial\omega)\bigr\} ,
\]
equipped with the norm
\[
    \|v\|_{\Hhalf(\mathcal E)}^2
    :=\|v\|_{H^{1/2}(\mathcal E)}^2
    +\int_{\mathcal E}\frac{v(x)^2}{\dist(x,\partial\mathcal E)}\,dx .
\]
The seminorm $|\cdot|_{H^{1/2}(\partial\omega)}$ is defined as above with $\mathcal E$ replaced by $\partial\omega$.
By \cite{XuZou1998} we have
\begin{equation}\label{eq:h00-equiv}
    \|v\|_{\Hhalf(\mathcal E)}\ \simeq\ |\tilde v|_{H^{1/2}(\partial\omega)}
    \qquad\forall v\in\Hhalf(\mathcal E) .
\end{equation}

\subsection{Discrete harmonic extension and Steklov--Poincar\'e
operators}\label{sec:harmonic}
In this subsection, we shall reduce the discrete problem \eqref{eq:discrete-problem} to an equation on the interface.
To do this, we introduce some notation.
Let $\Gamma$ be the interface of the red and black regions, and for each component $\Omega_k$, let $\Gamma_k$ denote the part of $\Gamma$ on its boundary:
\[
    \Gamma:=\bigl(\partial\Omega_R\cap\partial\Omega_B\bigr)\setminus\partial\Omega ,
    \qquad
    \Gamma_k:=\partial\Omega_k\cap\Gamma\qquad(k\in\Lambda),
\]
so that
\[
    \Gamma=\bigcup_{k\in\Lambda_R}\Gamma_k=\bigcup_{k\in\Lambda_B}\Gamma_k .
\]
We assume that the red--black interface $\Gamma$ is nonempty.
The interface nodes are
\[
    \Nh(\Gamma):=\Nh\cap\Gamma ,
    \qquad
    \Nh(\Gamma_k):=\Nh\cap\Gamma_k\qquad(k\in\Lambda).
\]

For a union $D$ of cells, let $V_h(D):=\{v|_D:\ v\in V_h\}$.
For a union $\gamma\subset\partial D$ of cell sides, let $\pi_\gamma:V_h(D)\to L^2(\gamma)$ denote the discrete trace.
For each $v\in V_h(D)$, the discrete trace $\pi_\gamma v$ depends only on the nodal values of $v$ on $\gamma$.
For both elements, the discrete trace preserves edge integrals: $\int_e\pi_\gamma v\,ds=\int_e v\,ds$ for every fine edge $e\subset\gamma$.
Its concrete form for the two finite element spaces is given in Sect.~\ref{sec:examples}.

We denote the traces on $\Gamma$, $\Gamma_k$ and $\partial\omega$ by $\pi_\Gamma$, $\pi_k$ and $\pi_\omega$, respectively, and define the interface trace spaces by
\[
    V_\Gamma:=\pi_\Gamma V_h,
    \qquad
    V_{\Gamma,k}:=\pi_kV_h(\Omega_k).
\]
Restricting a global trace to $\Gamma_k$ defines the operator
\[
    R_k:V_\Gamma\to V_{\Gamma,k},
    \qquad R_ku:=u|_{\Gamma_k}.
\]
\par

The corresponding dual trace spaces $V_\Gamma'$ and $V_{\Gamma,k}'$ consist of linear functionals on $V_\Gamma$ and $V_{\Gamma,k}$, respectively.
Writing $\langle\cdot,\cdot\rangle$ for both duality pairings, we define the annihilator of $E\subset V_\Gamma$ by
\begin{equation}\label{eq:annihilator}
    E^{\circ}:=\bigl\{r\in V_\Gamma':\ \langle r,v\rangle=0\ \forall v\in E\bigr\} .
\end{equation}

Then we extend the values on the boundary of a subdomain to its interior by discrete harmonic functions.
Let $V_{h,0}(\Omega_k)\subset V_h(\Omega_k)$ be the subspace of functions that vanish at every boundary node of $\Omega_k$.
For $u_k\in V_{\Gamma,k}$, the local discrete harmonic extension $\mathcal H_ku_k\in V_h(\Omega_k)$ is defined by
\begin{equation}\label{eq:harm-local}
    \pi_k\mathcal H_ku_k=u_k,
    \qquad
    a_k(\mathcal H_ku_k,v_k)=0
    \quad\forall v_k\in V_{h,0}(\Omega_k).
\end{equation}
Equivalently, $\mathcal H_ku_k$ minimizes $a_k(v_k,v_k)$ among all $v_k\in V_h(\Omega_k)$ with $\pi_kv_k=u_k$.

The local Steklov--Poincar\'e operator $S_k:V_{\Gamma,k}\to V_{\Gamma,k}'$ is defined by
\begin{equation}\label{eq:local-Steklov}
    \langle S_ku_k,v_k\rangle
    :=a_k(\mathcal H_ku_k,\mathcal H_kv_k)
    \qquad\forall u_k,v_k\in V_{\Gamma,k}.
\end{equation}
It is symmetric and positive semidefinite.

For $u\in V_\Gamma$, the global discrete harmonic extension $\mathcal Hu\in V_h$ is given by $(\mathcal Hu)|_{\Omega_k}:=\mathcal H_k(R_ku)$.
Assembling the local operators gives
\begin{equation}\label{eq:S-sum}
    S:=\sum_{k\in\Lambda}R_k'S_kR_k:V_\Gamma\to V_\Gamma',
\end{equation}
where the dual map $R_k':V_{\Gamma,k}'\to V_\Gamma'$ is defined by $\langle R_k'r,v\rangle=\langle r,R_kv\rangle$.
Hence
\begin{equation}\label{eq:global-energy}
    \langle Su,v\rangle
    =a_h(\mathcal Hu,\mathcal Hv)
    \qquad\forall u,v\in V_\Gamma.
\end{equation}

The operator $S$ is symmetric and positive definite: $\langle Su,u\rangle=0$ implies that $\mathcal Hu$ is constant on $\Omega$,
so $u=\pi_\Gamma\mathcal Hu$ vanishes by the Dirichlet condition.

Let $u_\Gamma:=\pi_\Gamma u_h$ and define $g\in V_\Gamma'$ by $\langle g,v\rangle:=(f,\mathcal H v)$.
Since $u_h-\mathcal H u_\Gamma$ has zero trace on $\Gamma$, \eqref{eq:harm-local} and \eqref{eq:discrete-problem} give
\[
    \langle Su_\Gamma,v\rangle
    =a_h(\mathcal H u_\Gamma,\mathcal H v)
    =(f,\mathcal H v)
    =\langle g,v\rangle
    \qquad\forall v\in V_\Gamma.
\]
Thus $u_\Gamma$ solves the Schur complement system
\begin{equation}\label{eq:Sug}
    Su_\Gamma=g .
\end{equation}
Its matrix form is given in Sect.~\ref{sec:matrix-impl}.
For $u,v\in V_\Gamma$ and $r,q\in V_\Gamma'$, we write $\langle u,v\rangle_S:=\langle Su,v\rangle$ and $\langle r,q\rangle_{S^{-1}}:=\langle r,S^{-1}q\rangle$.
The system \eqref{eq:Sug} is ill-conditioned for small $h$ and large contrast.
In the next section we construct a preconditioner for it.

\section{The coarse space and the preconditioner}\label{sec:coarse}

In this section, we first consider the Schur complement system \eqref{eq:Sug} and define its preconditioner for a general coarse space $V_0$ in Sect.~\ref{sec:precond}.
We then give its matrix form in Sect.~\ref{sec:matrix-impl}.
Finally, we construct a specific coefficient-robust coarse space in Sect.~\ref{sec:V0}.

\subsection{The Dirichlet--Neumann preconditioner}\label{sec:precond}

The preconditioner treats red and black subdomains differently.
Accordingly, we use $\Lambda=\Lambda_R\cup\Lambda_B$ to split the sum in \eqref{eq:S-sum} into red and black contributions:
\begin{equation}\label{eq:S-split}
    S=S_R+S_B,\qquad
    S_R:=\sum_{k\in\Lambda_R}R_k'\,S_k\,R_k,\qquad
    S_B:=\sum_{k\in\Lambda_B}R_k'\,S_k\,R_k .
\end{equation}
For any $u\in V_\Gamma$,
\begin{equation}\label{eq:SR-SB-energy}
    \begin{aligned}
    \langle S_Ru,u\rangle
    &=\sum_{k\in\Lambda_R}a_k\bigl(\mathcal H_kR_ku,\mathcal H_kR_ku\bigr)\ge0,\\
    \langle S_Bu,u\rangle
    &=\sum_{k\in\Lambda_B}a_k\bigl(\mathcal H_kR_ku,\mathcal H_kR_ku\bigr)\ge0,
    \end{aligned}
\end{equation}
so $S_R$ and $S_B$ are symmetric positive semidefinite.

A black component $\Omega_k$ is said to be \emph{floating} if it does not touch $\partial\Omega$.
We denote the corresponding index set by $\mathcal F\subset\Lambda_B$.
By \eqref{eq:SR-SB-energy}, a trace $u\in V_\Gamma$ belongs to $\krn S_B$ if and only if $\mathcal H_k R_k u$ is constant on each $\Omega_k$ ($k\in\Lambda_B$).
On non-floating components, this constant vanishes due to the homogeneous Dirichlet boundary condition,
whereas on floating components arbitrary constants are admissible and have zero energy.
Thus, $S_B$ is singular whenever $\mathcal F\neq\emptyset$.

For each $k\in\mathcal F$, let $1_{\Gamma_k}\in V_\Gamma$ take the value $1$ at the nodes in $\Nh(\Gamma_k)$ and $0$ at the remaining nodes in $\Nh(\Gamma)$.
Since the node sets $\Nh(\Gamma_k)$ ($k\in\Lambda_B$) are mutually disjoint, the functions $\{1_{\Gamma_k}\}_{k\in\mathcal F}$ form a basis of $K_B:=\krn S_B$.
Together with the symmetry of $S_B$, this yields
\begin{equation}\label{eq:KB}
    K_B=\spn\bigl\{1_{\Gamma_k}:\ k\in\mathcal F\bigr\},
    \qquad \dim K_B=\#\mathcal F ,
    \qquad \rang S_B=K_B^{\circ} .
\end{equation}

Let $V_0\subseteq V_\Gamma$ be a coarse space that contains $K_B$.
We construct such a space in Sect.~\ref{sec:V0}.
The preconditioner combines a coarse solver on $V_0$ with Neumann solvers on the black components.

We begin with the coarse operator $T_0:V_\Gamma'\to V_0$, which maps $r\in V_\Gamma'$ to the Galerkin solution $T_0r\in V_0$ of
\begin{equation}\label{eq:u0}
    \langle T_0r,v\rangle_S=\langle r,v\rangle\qquad\forall v\in V_0 .
\end{equation}
Taking $r=Su$ in \eqref{eq:u0} gives the coarse projection $P_0=T_0S:V_\Gamma\to V_0$.
It is the $\langle\cdot,\cdot\rangle_S$-orthogonal projection onto $V_0$, so
\begin{equation}\label{eq:P0}
    P_0u\in V_0,\qquad
    \langle u-P_0u,v\rangle_S=0\qquad\forall v\in V_0.
\end{equation}
This projection induces the $\langle\cdot,\cdot\rangle_S$-orthogonal splitting
\[
    V_\Gamma=V_0\ \oplus_S\ V_0^{\perp_S},
    \qquad
    V_0^{\perp_S}:=\{u\in V_\Gamma:\ \langle u,v\rangle_S=0\ \forall v\in V_0\},
\]
with $\rang P_0=V_0$ and $\krn P_0=V_0^{\perp_S}$.
To obtain a corresponding splitting of the residual space $V_\Gamma'$, we introduce the adjoint $P_0':V_\Gamma'\to V_\Gamma'$, defined by
\begin{equation}\label{eq:P0-dual}
    \langle P_0'r,v\rangle=\langle r,P_0v\rangle\qquad
    (r\in V_\Gamma',\ v\in V_\Gamma).
\end{equation}
\par The following lemma shows that the residual $(I-P_0')r$ after the coarse correction lies in $\rang S_B$.
\begin{lemma}\label{lem:decomp}
The adjoint satisfies $P_0'=SP_0S^{-1}=ST_0$ and is the $\langle\cdot,\cdot\rangle_{S^{-1}}$-orthogonal projection onto $SV_0$.
In particular,
\begin{equation}\label{eq:splitP0T}
    V_\Gamma'=SV_0\ \oplus_{S^{-1}}\ V_0^{\circ} ,
\end{equation}
and the kernel of $P_0'$ satisfies
\begin{equation}\label{eq:T0kernel}
    \krn P_0'=\krn T_0=V_0^{\circ}\ \subset\ K_B^{\circ}=\rang S_B .
\end{equation}
\end{lemma}
\begin{proof}
For $r\in V_\Gamma'$ and $v\in V_\Gamma$, set $u:=S^{-1}r$.
Since $P_0$ is an $S$-orthogonal projection, we have
\[
    \langle P_0'r,v\rangle
    =\langle r,P_0v\rangle
    =\langle u,P_0v\rangle_S
    =\langle P_0u,v\rangle_S
    =\langle SP_0S^{-1}r,v\rangle ,
\]
so $P_0'=SP_0S^{-1}=ST_0$, where the last equality follows from $P_0=T_0S$.
Since $S$ is bijective and $P_0$ is a projection, $P_0'=SP_0S^{-1}$ is a projection with $\rang P_0'=S(\rang P_0)=SV_0$.
The identity $P_0'=ST_0$ also gives $\krn P_0'=\krn T_0$.
By \eqref{eq:u0}, $T_0r=0$ if and only if $\langle r,v\rangle=0$ for every $v\in V_0$, so $\krn T_0=V_0^{\circ}$.

The range and kernel of $P_0'$ therefore give the direct sum in \eqref{eq:splitP0T}.
The spaces $SV_0$ and $V_0^{\circ}$ are orthogonal because $\langle Su,q\rangle_{S^{-1}}=\langle q,u\rangle=0$ for $u\in V_0$ and $q\in V_0^{\circ}$.
Thus $P_0'$ is the corresponding orthogonal projection.
Finally, since $K_B\subset V_0$, we have $V_0^\circ\subset K_B^\circ=\rang S_B$ by \eqref{eq:KB}.
\end{proof}

We now turn to the black solver.
By \eqref{eq:KB}, the Neumann equation $S_Bw=q$ is solvable for every $q\in K_B^{\circ}$, and the solution is unique up to an element of $K_B$.
We choose one solution $\widetilde S_B^{-1}q$ for each $q\in K_B^{\circ}$.
Let $P_B:V_\Gamma\to K_B$ denote the $\langle\cdot,\cdot\rangle_S$-orthogonal projection onto $K_B$.

\begin{definition}\label{def:TB}
The black Neumann operator $T_B:K_B^{\circ}\to V_\Gamma$ is defined by
\[
    T_Bq:=(I-P_B)\,\widetilde S_B^{-1}q\qquad(q\in K_B^{\circ}) .
\]
Here $T_Bq$ is the unique solution of $S_Bw=q$ that is $\langle\cdot,\cdot\rangle_S$-orthogonal to $K_B$.
Equivalently,
\begin{equation}\label{eq:TB}
    S_BT_Bq=q,\qquad \langle T_Bq,  v\rangle_S=0\ \ \forall v\in K_B .
\end{equation}
\end{definition}

Uniqueness in \eqref{eq:TB} implies that $T_B$ does not depend on the choice of $\widetilde S_B^{-1}$.
By symmetry of $S_B$, for $q,q'\in K_B^{\circ}$,
\begin{equation}\label{eq:TBsym}
    \langle q,T_Bq'\rangle=\langle S_BT_Bq,T_Bq'\rangle=\langle q',T_Bq\rangle .
\end{equation}
We then combine $T_0$ and $T_B$ in the hybrid form of balancing domain decomposition.

\begin{definition}\label{def:M}
The Dirichlet--Neumann preconditioner $\Minv:V_\Gamma'\to V_\Gamma$ is
\begin{equation}\label{eq:M}
    \Minv:=T_0+(I-P_0)\,T_B\,(I-P_0')
    =T_0+(I-P_0)\,\widetilde S_B^{-1}\,(I-P_0') .
\end{equation}
\end{definition}

The two expressions agree because $K_B\subset V_0$, so that $(I-P_0)P_B=0$ and
\begin{equation}\label{eq:absorb}
    (I-P_0)\,T_B=(I-P_0)(I-P_B)\,\widetilde S_B^{-1}
    =(I-P_0)\,\widetilde S_B^{-1}
    \qquad\text{on }K_B^{\circ}.
\end{equation}
The outer projection eliminates the component in $K_B$.
Consequently, $\Minv$ does not depend on the choice of $\widetilde S_B^{-1}$, and the constraint in \eqref{eq:TB} need not be enforced explicitly in the implementation.
We next verify the symmetry and positive definiteness required for the preconditioned conjugate gradient method.

\begin{lemma}\label{lem:M-spd}
The preconditioner $\Minv:V_\Gamma'\to V_\Gamma$ is symmetric and positive definite.
For $r\in V_\Gamma'$ with $r_\perp:=(I-P_0')r$, we have
\begin{equation}\label{eq:Mquad}
    \langle r,\Minv r\rangle
    =\langle T_0r,T_0r\rangle_S+\langle r_\perp,T_Br_\perp\rangle .
\end{equation}
\end{lemma}
\begin{proof}
\emph{Symmetry.}
The operator $T_0$ is symmetric, since for $r,q\in V_\Gamma'$ we have $T_0r,T_0q\in V_0$, and \eqref{eq:u0} gives
\[
    \langle r,T_0q\rangle
    =\langle T_0r,T_0q\rangle_S
    =\langle T_0q,T_0r\rangle_S
    =\langle q,T_0r\rangle .
\]
For the Neumann term, set $q_\perp:=(I-P_0')q$.
By Lemma~\ref{lem:decomp}, both $r_\perp$ and $q_\perp$ lie in $K_B^\circ$, so we can apply \eqref{eq:TBsym}.
Together with $(I-P_0)'=I-P_0'$, this gives
\[
    \bigl\langle r,(I-P_0)T_B(I-P_0')q\bigr\rangle
    =\langle r_\perp,T_Bq_\perp\rangle
    =\langle q_\perp,T_Br_\perp\rangle
    =\bigl\langle q,(I-P_0)T_B(I-P_0')r\bigr\rangle,
\]
which is symmetric in $r,q$.

\emph{Positive definiteness.}
Setting $q=r$ in the two displays and adding them gives \eqref{eq:Mquad}.
Both of its terms are nonnegative: $\langle T_0r,T_0r\rangle_S\ge0$ because $\langle\cdot,\cdot\rangle_S$ is an inner product, and
\[
    \langle r_\perp,T_Br_\perp\rangle
    =\langle S_BT_Br_\perp,T_Br_\perp\rangle\ \ge\ 0
\]
because $S_B$ is positive semidefinite.

If $\langle r,\Minv r\rangle=0$, both terms in \eqref{eq:Mquad} vanish.
The first gives $T_0r=0$, so \eqref{eq:T0kernel} implies $P_0'r=0$ and hence $r_\perp=r$.
The second then gives $\langle S_BT_Br,T_Br\rangle=0$.
Since $S_B$ is symmetric positive semidefinite, $S_BT_Br=0$.
By \eqref{eq:TB}, $S_BT_Br=r$, so $r=0$.
\end{proof}

\subsection{Matrix form of the algorithm}\label{sec:matrix-impl}
We now give the matrix form of the preconditioner.
In this subsection, boldface symbols denote vectors and matrices.
In particular, $\mathbf u_I$ and $\mathbf u_\Gamma$ collect the nodal values of $u_h$ inside the components and on the interface, respectively.
The corresponding load vectors are denoted by $\mathbf f_I$ and $\mathbf f_\Gamma$.
Then \eqref{eq:discrete-problem} becomes
\begin{equation}\label{eq:block-system}
    \begin{pmatrix}
        \mathbf{A}_{II}&\mathbf{A}_{I\Gamma}\\
        \mathbf{A}_{\Gamma I}&\mathbf{A}_{\Gamma\Gamma}
    \end{pmatrix}
    \begin{pmatrix}\mathbf u_I\\ \mathbf u_\Gamma\end{pmatrix}
    =
    \begin{pmatrix}\mathbf f_I\\ \mathbf f_\Gamma\end{pmatrix}.
\end{equation}
Substituting $\mathbf u_I=\mathbf{A}_{II}^{-1}(\mathbf f_I-\mathbf{A}_{I\Gamma}\mathbf u_\Gamma)$ into the second block row gives the Schur complement system
\begin{equation}\label{eq:S-matrix}
    \mathbf{S}_h\mathbf u_\Gamma=\mathbf g,
\end{equation}
where $\mathbf{S}_h=\mathbf{A}_{\Gamma\Gamma}-\mathbf{A}_{\Gamma I}\mathbf{A}_{II}^{-1}\mathbf{A}_{I\Gamma},\ \mathbf g=\mathbf f_\Gamma-\mathbf{A}_{\Gamma I}\mathbf{A}_{II}^{-1}\mathbf f_I.$
For a trace $v\in V_\Gamma$ with nodal vector $\mathbf v$, $\mathcal Hv$ has interior nodal vector $-\mathbf{A}_{II}^{-1}\mathbf{A}_{I\Gamma}\mathbf v$.
Since the subdomains share no interior nodes, $\mathbf{A}_{II}$ is block diagonal, with one block per subdomain.
The Schur complement $\mathbf{S}_h$ need not be assembled explicitly.
Applying $\mathbf{S}_h$ to a vector requires one Dirichlet solve on each subdomain, and these solves can be performed in parallel.

For $v\in V_\Gamma$ with nodal vector $\mathbf v$, we have $\langle Su_\Gamma,v\rangle=\mathbf v^{\top}\mathbf{S}_h\mathbf u_\Gamma$ and $\langle g,v\rangle=\mathbf v^{\top}\mathbf g$.
Thus \eqref{eq:S-matrix} is the matrix form of \eqref{eq:Sug}.

We next describe how to solve the singular Neumann systems on the floating black components.
Let $\mathbf{S}_{B,h}$ be the matrix of $S_B$ in \eqref{eq:S-split}, and let $\mathbf 1_k$ be the nodal vector of $1_{\Gamma_k}$.
By \eqref{eq:KB}, the kernel of $\mathbf{S}_{B,h}$ is spanned by $\{\mathbf 1_k:k\in\mathcal F\}$.
For each $k\in\mathcal F$ we choose a node $p_k\in\Gamma_k$ and let $\mathbf{e}_{p_k}$ denote the unit vector at $p_k$.
We replace $\mathbf{S}_{B,h}$ by
\begin{equation}\label{eq:regular}
    \widehat{\mathbf{S}}_{B,h}:=\mathbf{S}_{B,h}+\alpha\sum_{k\in\mathcal F}\mathbf{e}_{p_k}\mathbf{e}_{p_k}^{\top}
    \qquad(\alpha>0) .
\end{equation}
This matrix is positive definite.
Indeed, $\mathbf v^{\top}\widehat{\mathbf{S}}_{B,h}\mathbf v =\mathbf v^{\top}\mathbf{S}_{B,h}\mathbf v+\alpha\sum_{k\in\mathcal F} v_{p_k}^2$ vanishes only if $\mathbf v$ lies in the kernel of $\mathbf{S}_{B,h}$
and $v_{p_k}=0$ for every $k\in\mathcal F$.
Since $v_{p_k}$ is the coefficient of $\mathbf 1_k$ in the expansion of $\mathbf v$ in the kernel basis, all coefficients vanish and $\mathbf v=0$.
For $q\in K_B^\circ$, its coordinate vector $\mathbf q$ satisfies $\mathbf 1_k^{\top}\mathbf q=0$ for all $k\in\mathcal F$.
Let $\mathbf w=\widehat{\mathbf{S}}_{B,h}^{-1}\mathbf q$.
Multiplying $\widehat{\mathbf{S}}_{B,h}\mathbf w=\mathbf q$ by $\mathbf 1_k^{\top}$ and using $\mathbf 1_k^{\top}\mathbf{S}_{B,h}=0$ gives $\alpha\,w_{p_k}=0$ for each $k\in\mathcal F$.
Hence the added term in \eqref{eq:regular} vanishes and $\mathbf{S}_{B,h}\mathbf w=\mathbf q$.
On compatible right-hand sides, we may therefore use $\widehat{\mathbf{S}}_{B,h}^{-1}$ for $\widetilde S_B^{-1}$.
In the implementation, we choose $\alpha$ as the largest absolute diagonal entry of the black stiffness matrix before interior elimination and use the same value for all floating components.

Finally we assemble the preconditioner.
Let the columns of $\mathbf{Z}$ be nodal vectors representing a basis of $V_0$ and set $\mathbf{S}_0:=\mathbf{Z}^{\top}\mathbf{S}_h\mathbf{Z}$.
The coarse projection is then $\mathbf{P}_{0,h}:=\mathbf{Z}\mathbf{S}_0^{-1}\mathbf{Z}^{\top}\mathbf{S}_h$.
With $\widehat{\mathbf{S}}_{B,h}$ from \eqref{eq:regular}, the preconditioner \eqref{eq:M} for \eqref{eq:S-matrix} reads
\begin{equation}\label{eq:M-matrix}
    \mathbf{M}_h^{-1}=\mathbf{Z}\mathbf{S}_0^{-1}\mathbf{Z}^{\top}
    +(\mathbf{I}-\mathbf{P}_{0,h})\,\widehat{\mathbf{S}}_{B,h}^{-1}\,(\mathbf{I}-\mathbf{P}_{0,h}^{\top}) .
\end{equation}
Since $\widehat{\mathbf{S}}_{B,h}$ is block diagonal over the black components,
one direct application of $\mathbf{M}_h^{-1}$ to a general residual requires two coarse solves with matrix $\mathbf{S}_0$ and one Neumann solve per black component.
The Neumann solves are independent and can be performed in parallel.

\subsection{Construction of the coarse space}
\label{sec:V0}\label{sec:SB-kernel}

In Sect.~\ref{sec:precond}, the inclusion $K_B\subset V_0$ ensures that the residual after the coarse correction is compatible with the black Neumann problems.
We now choose the additional coarse functions to obtain the cellwise mean conditions needed for the energy comparison.
These conditions will allow us to apply a Poincar\'e inequality on individual cells of size $H$, independently of the diameters of the black components.

\begin{figure}[!ht]
\centering
\includegraphics[width=0.84\textwidth]{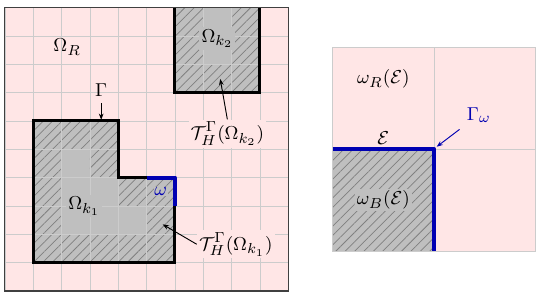}
\caption[Interface cells in floating and non-floating black components]{%
The black component $\Omega_{k_1}$ is floating, and $\Omega_{k_2}$ is non-floating.
The interface cells are hatched.
In the enlarged view, $\Gamma_\omega$ is shown in blue and $\mathcal E$ is its horizontal side}
\label{fig:cells}
\end{figure}

We first define the interface cells and the averages over their interface parts.
For a black cell $\omega$, the part of $\partial\omega$ that lies on the interface is
\[
    \Gamma_\omega:=\partial\omega\cap\Gamma ,
\]
and $\omega$ is called an \emph{interface cell} when $|\Gamma_\omega|>0$.
Here $|\Gamma_\omega|$ denotes the length of $\Gamma_\omega$.
A coarse cell side $\mathcal E$ is called an \emph{interface side} if $\lvert\mathcal E\cap\Gamma\rvert>0$.
We denote its adjacent red and black cells by $\omega_R(\mathcal E)$ and $\omega_B(\mathcal E)$, respectively.
In particular, $\omega_B(\mathcal E)$ is an interface cell (see Figure~\ref{fig:cells} for an illustration).
We collect the interface cells in the sets
\[
    \TG(\Omega_k)
    :=\{\omega\subset\Omega_k:\ |\Gamma_\omega|>0\}
    \quad(k\in\Lambda_B),
    \qquad
    \TG:=\bigcup_{k\in\Lambda_B}\TG(\Omega_k) .
\]

\FloatBarrier

\begin{definition}\label{def:chi}
For an interface cell $\omega\in\TG$, let $\chi_\omega\in V_\Gamma'$ be the functional giving the average over $\Gamma_\omega$,
\begin{equation}\label{eq:chi}
    \langle\chi_\omega,v\rangle
    :=\frac{1}{|\Gamma_\omega|}
    \int_{\Gamma_\omega}v\,ds
    \qquad(v\in V_\Gamma) .
\end{equation}
\end{definition}

We therefore seek a black Neumann correction with zero average over each $\Gamma_\omega$.
On each floating component, we enforce equal interface averages and subtract their common value from the correction.
For any coarse space $V_0\supset K_B$ and residual $r\in V_\Gamma'$, let $r_0:=(I-P_0')r\in V_0^\circ$ and $u:=T_Br_0$, so that $S_Bu=r_0$.
If $\psi\in V_0$ solves $S_B\psi=q$, symmetry of $S_B$ gives
\[
    \langle q,u\rangle
    =\langle S_B\psi,u\rangle
    =\langle S_Bu,\psi\rangle
    =\langle r_0,\psi\rangle=0.
\]
The last equality holds because $r_0$ vanishes on $V_0$ and $\psi\in V_0$.
Thus, including $\psi$ in $V_0$ enforces the constraint $\langle q,u\rangle=0$.

The Neumann right-hand sides must belong to $K_B^\circ$.
For the average functionals, compatibility is determined by
\begin{equation}\label{eq:chik}
    \langle\chi_\omega,1_{\Gamma_k}\rangle
    =
    \begin{cases}
        1, & \omega\in\TG(\Omega_k),\\
        0, & \omega\notin\TG(\Omega_k),
    \end{cases}
    \qquad(k\in\mathcal F).
\end{equation}

On non-floating components, $\chi_\omega\in K_B^\circ$, so we use it directly to enforce zero averages.
On a floating component, $\chi_\omega\notin K_B^\circ$, so we use differences of the average functionals to ensure compatibility and enforce equal averages.
Subtracting their common value then gives zero averages without changing the black energy.

\begin{definition}\label{def:Q0}
Fix an interface cell $\omega_k^\ast\in\TG(\Omega_k)$ for each $k\in\mathcal F$.
For $k\in\Lambda_B$ and $\omega\in\TG(\Omega_k)$, let
\begin{equation}\label{eq:qomega}
    q_\omega:=
    \begin{cases}
        \chi_\omega-\chi_{\omega_k^\ast},
        & k\in\mathcal F,\\[4pt]
        \chi_\omega,
        & k\in\Lambda_B\setminus\mathcal F.
    \end{cases}
\end{equation}
We define the \emph{constraint space} as their span,
\begin{equation}\label{eq:Q0}
    Q_0:=\spn\bigl\{q_\omega:\ \omega\in\TG\bigr\}
    \ \subset\ V_\Gamma' .
\end{equation}
\end{definition}

By \eqref{eq:qomega}, a linear combination of the $\chi_\omega$ belongs to $Q_0$ if and only if its coefficients sum to zero on each floating component.
Hence
\begin{equation}\label{eq:Q0-alt}
    Q_0=
    \Bigl\{
        \sum_{\omega\in\TG}c_\omega\chi_\omega:\
        \sum_{\omega\in\TG(\Omega_k)}c_\omega=0
        \ \ \forall k\in\mathcal F
    \Bigr\}.
\end{equation}
Thus $Q_0$ is independent of the choice of reference cells $\omega_k^\ast$.

By \eqref{eq:chik} and \eqref{eq:Q0-alt}, $Q_0\subset K_B^{\circ}=\rang S_B$, so every $q\in Q_0$ admits a Neumann solution.
We include these solutions together with $K_B$ in the coarse space.

\begin{definition}\label{def:V0}
The coarse space is the $S_B$-preimage of $Q_0$,
\begin{equation}\label{eq:V0}
    V_0:=\{v\in V_\Gamma:\ S_Bv\in Q_0\}.
\end{equation}
\end{definition}

For $k\in\Lambda_B$ and $\omega\in\TG(\Omega_k)$, choose a solution $\psi_\omega\in V_\Gamma$ of
\begin{equation}\label{eq:phi}
    S_B\psi_\omega=q_\omega.
\end{equation}
The solution is unique up to an element of $K_B$.
We set $\psi_{\omega_k^\ast}:=0$ for $k\in\mathcal F$.
Since $S_B$ is block diagonal over the black components and $q_\omega$ is supported on $\Gamma_k$, we choose $\psi_\omega$ to vanish outside $\Gamma_k$.
Each such function is therefore obtained from a Neumann solve on $\Omega_k$, and the computations on different black components are independent.
For each $k\in\Lambda_B$, define
\[
    V_{0,k}
    :=\spn\bigl\{\psi_\omega:\ \omega\in\TG(\Omega_k)\bigr\}.
\]

Since $h<H$, each $\Gamma_\omega$ contains a node of $\Nh$ that belongs to no other black interface cell, so the functionals $\{\chi_\omega\}_{\omega\in\TG}$ are linearly independent.
By \eqref{eq:qomega}, the nonzero $q_\omega$ form a basis of $Q_0$.
Omitting one reference cell per floating component gives $\dim Q_0=\#\TG-\#\mathcal F$.

For every $v\in V_0$, we can write $S_Bv=\sum_{\omega\in\TG}c_\omega q_\omega$ with $c_\omega\in\mathbb R$.
Since $S_B\psi_\omega=q_\omega$, $v-\sum_{\omega\in\TG}c_\omega\psi_\omega\in K_B$.
Since the nonzero $q_\omega$ are linearly independent, $K_B\cap\spn\{\psi_\omega\}=\{0\}$.
Together with the disjoint supports of the $V_{0,k}$, this gives
\begin{equation}\label{eq:V0-span}
    V_0=K_B\oplus V_{0,B},
    \qquad
    V_{0,B}:=\bigoplus_{k\in\Lambda_B}V_{0,k}.
\end{equation}

The space $V_0$ is independent of the choice of $\psi_\omega$, since any two solutions of \eqref{eq:phi} differ by an element of $K_B$.
Since $S_B:V_0\to Q_0$ is surjective with kernel $K_B$, \eqref{eq:KB} and the dimension of $Q_0$ give
\begin{equation}\label{eq:key}
    \dim V_0
    =\dim K_B+\dim Q_0
    =\#\mathcal F+(\#\TG-\#\mathcal F)
    =\#\TG .
\end{equation}
Thus the construction uses one coarse degree of freedom per black interface cell.

\section[Condition-number bounds in the resolved case]{Condition-number bounds in the resolved case}\label{sec:analysis}

With the coarse space $V_0$ defined above, we estimate the spectral condition number of the preconditioned operator,
\[
    \kappa(\Minv S)=\frac{\lambda_{\max}(\Minv S)}{\lambda_{\min}(\Minv S)} .
\]
We first state the assumptions on $V_h$ and the main result in Sect.~\ref{sec:main}.
To prove this result, we reduce the condition-number estimate to a Rayleigh quotient in Sect.~\ref{sec:reduction} and bound this quotient in Sect.~\ref{sec:bounds}.
Finally we verify the assumptions for the conforming $P_1$ and Crouzeix--Raviart spaces in Sect.~\ref{sec:examples}.
In Sect.~\ref{sec:varying}, we extend the result to unresolved two-valued coefficients.

\subsection{Assumptions and the main result}\label{sec:main}

The analysis of both elements requires the same four properties of $V_h$, which are collected in Assumption~\ref{ass:tools} below and verified in Sect.~\ref{sec:examples}.
To state these properties, let $\mathcal E$ be a side of a cell $\omega$.
For $v\in V_h(\omega)$, the operator $\pi_\omega^{\mathcal E}$ keeps the nodal values of $v$ in the interior $\mathring{\mathcal E}$ of the side
and sets the values at all other boundary nodes to zero.
Thus
\begin{equation}\label{eq:trunc}
    \pi_\omega^{\mathcal E}:V_h(\omega)\to\pi_\omega V_h(\omega) ,
    \qquad
    (\pi_\omega^{\mathcal E}v)(x):=
    \begin{cases}
        v(x), & x\in\Nh\cap\mathring{\mathcal E} ,\\[3pt]
        0, & x\in\Nh\cap\partial\omega\setminus\mathring{\mathcal E} .
    \end{cases}
\end{equation}
We denote the local discrete harmonic extension of $\pi_\omega^{\mathcal E}v$ by
\[
    v^{\mathcal E}_\omega:=\mathcal H_\omega\bigl(\pi_\omega^{\mathcal E}v\bigr) ,
\]
where $\mathcal H_\omega$ is the discrete harmonic extension on $\omega$ with respect to the unweighted seminorm $|\cdot|_{h,\omega}$.
Hence $\mathcal H_\omega$ does not depend on the coefficient.

\begin{assumption}\label{ass:tools}
There is a constant $C>0$ such that the following properties hold for every cell $\omega\in\TH$, every side $\mathcal E$ of $\omega$ and every $v\in V_h(\omega)$.
\begingroup
\renewcommand{\theenumi}{\roman{enumi}}
\renewcommand{\labelenumi}{(\theenumi)}
\begin{enumerate}[(i)]
\item If $\gamma\subset\partial\omega$ is a nonempty union of sides and $\int_\gamma v\,ds=0$, then
    \begin{equation}\label{eq:PF}
        \|v\|_{0,\omega}\ \le\ C\,H\,|v|_{h,\omega} .
    \end{equation}
\item There is a function $\theta_{\mathcal E}(v)\in\Hhalf(\mathcal E)$, depending only on the nodal values of $v$ on $\mathring{\mathcal E}$, such that
    \begin{equation}\label{eq:edge-transfer}
        \bigl|v^{\mathcal E}_\omega\bigr|_{h,\omega}
        \ \simeq\ \bigl\|\theta_{\mathcal E}(v)\bigr\|_{\Hhalf(\mathcal E)} .
    \end{equation}
    If the two cells have the same nodal values on $\mathring{\mathcal E}$, they give the same $\theta_{\mathcal E}(v)$.
\item The discrete Sobolev inequality holds:
    \begin{equation}\label{eq:Linfty}
        \|v\|_{L^\infty(\omega)}^2
        \ \le\ C\bigl(1+\log(H/h)\bigr)\bigl(H^{-2}\|v\|_{0,\omega}^2+|v|_{h,\omega}^2\bigr) .
    \end{equation}
\item The edge lemma holds:
    \begin{equation}\label{eq:log-bound}
        |v^{\mathcal E}_\omega|_{h,\omega}^2
        \ \le\ C\bigl(1+\log(H/h)\bigr)^2\bigl(H^{-2}\|v\|_{0,\omega}^2+|v|_{h,\omega}^2\bigr) .
    \end{equation}
\end{enumerate}
\endgroup
\end{assumption}

These four properties yield the following condition-number bound.

\begin{theorem}\label{thm:main}
Suppose Assumption~\ref{ass:tools} holds and set $\varepsilon:=\nu_R/\nu_B\le1$.
Then
\begin{equation}\label{eq:kappa}
    \kappa(\Minv S)\ \le\ 1+C\,\varepsilon\,\bigl(1+\log(H/h)\bigr)^2.
\end{equation}
\end{theorem}

We prove the theorem in Sect.~\ref{sec:bounds}.

\begin{remark}\label{rem:component-geometry}
We derive the estimates on individual cells, so \eqref{eq:kappa} involves the cell size $H$ and the mesh size $h$ through the ratio $H/h$.
This bound is independent of the number, location, shape and diameter of the red and black components.    
For fixed $H/h$, the bound tends to $1$ as $\nu_R/\nu_B$ decreases to zero, so the method benefits from a large ratio $\nu_B/\nu_R$.
\end{remark}

\subsection{Reduction to a Rayleigh quotient}\label{sec:reduction}

To prove the condition-number bound \eqref{eq:kappa},
we first characterize the smallest and largest eigenvalues of $\Minv S$ in terms of a Rayleigh quotient on $V_0^{\circ}$.
The operator $S$ is symmetric positive definite, and $\Minv$ has the same properties by Lemma~\ref{lem:M-spd}.
Thus, $\Minv S$ is self-adjoint and positive definite with respect to the inner product $\langle\cdot,\cdot\rangle_S$.
Its eigenvalues are therefore real and positive.
With $r=Su$, its Rayleigh quotient is
\[
    \frac{\langle\Minv Su,u\rangle_S}{\langle u,u\rangle_S}
    =\frac{\langle r,\Minv r\rangle}{\langle r,S^{-1}r\rangle}.
\]
Hence
\begin{equation}\label{eq:rayleigh}
    \lambda_{\min}(\Minv S)
    =\min_{0\ne r\in V_\Gamma'}\frac{\langle r,\Minv r\rangle}{\langle r,S^{-1}r\rangle},
    \qquad
    \lambda_{\max}(\Minv S)
    =\max_{0\ne r\in V_\Gamma'}\frac{\langle r,\Minv r\rangle}{\langle r,S^{-1}r\rangle}.
\end{equation}

Since $V_0^{\circ}\subset K_B^{\circ}$, $T_Br$ is defined for $r\in V_0^{\circ}$.
We set
\begin{equation}\label{eq:rho}
    \rho(r):=\frac{\langle r,T_Br\rangle}{\langle r,S^{-1}r\rangle}
    \qquad(0\ne r\in V_0^{\circ}) .
\end{equation}
\begin{lemma}\label{lem:reduction}
The smallest and largest eigenvalues of $\Minv S$ are given by
\begin{equation}\label{eq:reduction}
    \begin{aligned}
    \lambda_{\min}(\Minv S)
    &=\min\Bigl\{1,\ \min_{0\ne r\in V_0^{\circ}}\rho(r)\Bigr\},\\
    \lambda_{\max}(\Minv S)
    &=\max\Bigl\{1,\ \max_{0\ne r\in V_0^{\circ}}\rho(r)\Bigr\}.
    \end{aligned}
\end{equation}
\end{lemma}
\begin{proof}
For $0\ne r\in V_\Gamma'$, consider the splitting $r=r_1+r_2$ in \eqref{eq:splitP0T}.
Set $v_0:=T_0r\in V_0$.
Then $r_1=P_0'r=Sv_0$ and $r_2=(I-P_0')r\in V_0^{\circ}$.
We evaluate $\Minv$ on the two parts.
Since $P_0'$ is a projection, $(I-P_0')r_1=0$, while $T_0r_1=T_0Sv_0=P_0v_0=v_0$.
Since $r_2\in V_0^{\circ}=\krn T_0=\krn P_0'$ by \eqref{eq:T0kernel}, we have $T_0r_2=0$ and $(I-P_0')r_2=r_2$.
Hence \eqref{eq:M} gives
\[
    \Minv r_1=v_0=S^{-1}r_1 ,
    \qquad
    \Minv r_2=(I-P_0)T_Br_2 .
\]
Both $v_0$ and $P_0T_Br_2$ lie in $V_0$ and are annihilated by $r_2$.
Using the symmetry of $\Minv$, we obtain
\[
\begin{aligned}
    \langle r_1,\Minv r_2\rangle
    &=\langle r_2,\Minv r_1\rangle=\langle r_2,v_0\rangle=0 ,\\
    \langle r_2,\Minv r_2\rangle
    &=\langle r_2,T_Br_2\rangle-\langle r_2,P_0T_Br_2\rangle
    =\langle r_2,T_Br_2\rangle .
\end{aligned}
\]
Combining these identities with $\Minv r_1=S^{-1}r_1$ gives
\[
    \langle r,\Minv r\rangle
    =\langle r_1,S^{-1}r_1\rangle+\langle r_2,T_Br_2\rangle .
\]
The $\langle\cdot,\cdot\rangle_{S^{-1}}$-orthogonality in \eqref{eq:splitP0T} gives
\[
    \langle r,S^{-1}r\rangle
    =\langle r_1,S^{-1}r_1\rangle+\langle r_2,S^{-1}r_2\rangle .
\]
Set $\sigma_1:=\langle r_1,S^{-1}r_1\rangle\ge0$ and $\sigma_2:=\langle r_2,S^{-1}r_2\rangle\ge0$.
For $r_2\ne0$, the Rayleigh quotient
\[
    \frac{\langle r,\Minv r\rangle}{\langle r,S^{-1}r\rangle}
    =\frac{\sigma_1\cdot1+\sigma_2\cdot\rho(r_2)}{\sigma_1+\sigma_2}
\]
is a weighted average of $1$ and $\rho(r_2)$.
It equals $1$ when $r_2=0$ and $\rho(r_2)$ when $r_1=0$.
Taking the minimum and maximum in \eqref{eq:rayleigh} gives \eqref{eq:reduction}.
\end{proof}

To estimate $\rho$, consider the two solutions with the same right-hand side $r\in V_0^{\circ}$:
\begin{equation}\label{eq:twosolves}
    u_S:=S^{-1}r,\qquad u_B:=T_Br,\qquad Su_S=r=S_Bu_B.
\end{equation}
The quotient compares the black energy of $u_B$ with the total energy of $u_S$:
\begin{equation}\label{eq:rho-solves}
    \rho(r)=\frac{\langle S_Bu_B,u_B\rangle}{\langle Su_S,u_S\rangle} .
\end{equation}
The next two lemmas collect the properties of $u_B$ needed in Sect.~\ref{sec:bounds}.
Lemma~\ref{lem:TBW} identifies the range of $T_B$.
Lemma~\ref{lem:cellmeans} then shows how to subtract a kernel component so that the average over $\Gamma_\omega$ vanishes for every interface cell $\omega$.

Define
\begin{equation}\label{eq:W}
    W:=\bigl\{u\in V_\Gamma:\ S_Bu\in V_0^{\circ},\quad
        \langle u,z\rangle_S=0\ \ \forall z\in K_B\bigr\} .
\end{equation}
\begin{lemma}\label{lem:TBW}
The map $T_B:V_0^{\circ}\to W$ is a bijection with inverse $S_B|_W$.
Moreover, the following orthogonality relation holds:
\begin{equation}\label{eq:Wmoments}
    \langle q,u\rangle=0\qquad\forall q\in Q_0,\ u\in W .
\end{equation}
\end{lemma}
\begin{proof}
For $r\in V_0^\circ\subset K_B^\circ$, \eqref{eq:TB} gives $S_BT_Br=r$ and $T_Br\perp_S K_B$, so $T_Br\in W$.
Conversely, if $u\in W$, then $r:=S_Bu\in V_0^\circ$ and $u\perp_S K_B$.
By uniqueness in Definition~\ref{def:TB}, $u=T_Br=T_BS_Bu$.

Finally, $Q_0$ is spanned by $q_\omega=S_B\psi_\omega$ with $\psi_\omega\in V_0$.
For $u\in W$, symmetry of $S_B$ and $S_Bu\in V_0^{\circ}$ give
\[
    \langle q_\omega,u\rangle=\langle S_B\psi_\omega,u\rangle
    =\langle S_Bu,\psi_\omega\rangle=0 ,
\]
which proves \eqref{eq:Wmoments}.
\end{proof}

\begin{lemma}\label{lem:cellmeans}
For every $u\in W$ there is $z\in K_B$ such that $\hat u:=u-z$ has zero average over each $\Gamma_\omega$,
\begin{equation}\label{eq:zeromeans}
    \langle\chi_\omega,\hat u\rangle=0\qquad\forall\omega\in\TG ,
\end{equation}
and the black and red energies of $u$ and $\hat u$ satisfy
\begin{equation}\label{eq:swap}
    \langle S_B\hat u,\hat u\rangle=\langle S_Bu,u\rangle,
    \qquad
    \langle S_Ru,u\rangle\le\langle S_R\hat u,\hat u\rangle .
\end{equation}
\end{lemma}
\begin{proof}
Writing \eqref{eq:Wmoments} for $q=q_\omega$ gives, for $\omega\in\TG(\Omega_k)$,
\[
\begin{aligned}
    \langle\chi_\omega,u\rangle&=\langle\chi_{\omega_k^\ast},u\rangle=:c_k
    &&(k\in\mathcal F),\\[2pt]
    \langle\chi_\omega,u\rangle&=0
    &&(k\in\Lambda_B\setminus\mathcal F).
\end{aligned}
\]
For $z:=\sum\limits_{k\in\mathcal F}c_k1_{\Gamma_k}\in K_B$, \eqref{eq:chik} then gives $\langle\chi_\omega,\hat u\rangle=0$ for every $\omega\in\TG$.
Since $S_Bz=0$,
\[
    \langle S_B\hat u,\hat u\rangle
    =\langle S_Bu,u\rangle-2\langle S_Bz,u\rangle+\langle S_Bz,z\rangle
    =\langle S_Bu,u\rangle .
\]
By \eqref{eq:S-split} and symmetry of $S_B$,
\[
    \langle S_Ru,z\rangle=\langle u,z\rangle_S-\langle S_Bz,u\rangle=0 ,
\]
where $S_Bz=0$ and $\langle u,z\rangle_S=0$ by \eqref{eq:W}.
Thus
\[
    \langle S_R\hat u,\hat u\rangle
    =\langle S_Ru,u\rangle-2\langle S_Ru,z\rangle+\langle S_Rz,z\rangle
    =\langle S_Ru,u\rangle+\langle S_Rz,z\rangle
    \ \ge\ \langle S_Ru,u\rangle ,
\]
which completes the proof of the lemma.
\end{proof}

\subsection{Energy comparison and the proof of the main result}\label{sec:CRcomp}\label{sec:bounds}

To prove the condition-number estimate in Theorem~\ref{thm:main}, we first bound
the red energy by the black energy on $W$.

\begin{theorem}\label{thm:CRcomp}
Let Assumption~\ref{ass:tools} be satisfied.
Then there exists a constant $C>0$ such that for every $u\in W$,
\begin{equation}\label{eq:CR-comparison}
    \langle S_Ru,u\rangle\ \le C\,
    \varepsilon\,\bigl(1+\log(H/h)\bigr)^2\,\langle S_Bu,u\rangle .
\end{equation}
\end{theorem}
\begin{proof}
We proceed in three steps.
Fix $u\in W$ and choose $z\in K_B$ as in Lemma~\ref{lem:cellmeans}, so that $\hat u:=u-z$ has zero average over each $\Gamma_\omega$.
Set $U:=\mathcal H\hat u\in V_h$, which equals $\mathcal H_kR_k\hat u$ on each $\Omega_k$.
For each interface side $\mathcal E$, write $\omega_R:=\omega_R(\mathcal E)$ and $\omega_B:=\omega_B(\mathcal E)$.
Let $\mathcal V(\TH)$ be the set of vertices of $\TH$.
For each $p\in\Nh(\Gamma)\cap\mathcal V(\TH)$, we fix an interface cell $\omega_B(p)\in\TG$ with an interface side ending at $p$.
The vertex terms occur only for the conforming $P_1$ element.

First we bound the red energy by terms on the interface sides and vertices.
For each interface side $\mathcal E$, let $\Omega_k$ be the red component containing $\omega_R$ and set
\[
    \phi_R^{\mathcal E}:=\mathcal H_{\omega_R}
    \bigl(\pi_{\omega_R}^{\mathcal E}U\bigr)=U^{\mathcal E}_{\omega_R}\in V_h(\omega_R) .
\]
Since its boundary nodal values vanish outside $\mathring{\mathcal E}$, we extend $\phi_R^{\mathcal E}$ by zero to $\Omega_k$ and set
\[
    \Phi_k:=\!\!\sum_{\mathring{\mathcal E}\subset\Gamma_k}\!\!\phi_R^{\mathcal E}
    \ +\!\!\!\sum_{p\in\Nh(\Gamma_k)\cap\mathcal V(\TH)}\!\!\!\hat u(p)\,\varphi_p\big|_{\Omega_k}
    \qquad(k\in\Lambda_R) ,
\]
where $\varphi_p\in V_h$ is the nodal basis function at $p$.

The side terms reproduce $\hat u$ at the nodes in the interior of each interface side, and the vertex terms give its values at the remaining interface nodes.
Since $\pi_k\Phi_k=R_k\hat u=\pi_kU$, the minimization property in \eqref{eq:harm-local} gives $a_k(U,U)\le a_k(\Phi_k,\Phi_k)$.
By \eqref{eq:swap}, \eqref{eq:SR-SB-energy} and $\nu_\omega\le\nu_R$ on $\Omega_R$, we obtain
\begin{align}
    \langle S_Ru,u\rangle
    &\ \le\ \langle S_R\hat u,\hat u\rangle
    =\sum_{k\in\Lambda_R}a_k(U,U)
    \ \le\ \sum_{k\in\Lambda_R}a_k(\Phi_k,\Phi_k)\nonumber\\
    &\ \le\ \nu_R\sum_{k\in\Lambda_R}|\Phi_k|_{h,\Omega_k}^2 .\label{eq:red-step}
\end{align}

On each red cell, at most four side terms and four vertex terms contribute to $\Phi_k$.
We apply the Cauchy--Schwarz inequality on each cell and sum over $\omega\subset\Omega_k$.
Using $|\varphi_p|_{h,\Omega}\le C$, which follows by scaling on the shape-regular triangles incident to $p$, we obtain
\[
    |\Phi_k|_{h,\Omega_k}^2
    \ \le C\Bigl(\sum_{\mathring{\mathcal E}\subset\Gamma_k}\!\!
    |\phi_R^{\mathcal E}|_{h,\omega_R}^2
    +\!\!\!\sum_{p\in\Nh(\Gamma_k)\cap\mathcal V(\TH)}\!\!\!\hat u(p)^2\Bigr) .
\]
Summing this estimate over the red components and using \eqref{eq:red-step}, we obtain
\begin{equation}\label{eq:CRcomp-edges}
    \langle S_Ru,u\rangle
    \ \le C\,\nu_R\Bigl(\sum_{\mathring{\mathcal E}\subset\Gamma}
    |\phi_R^{\mathcal E}|_{h,\omega_R}^2
    +\!\!\!\sum_{p\in\Nh(\Gamma)\cap\mathcal V(\TH)}\!\!\!\hat u(p)^2\Bigr) .
\end{equation}

Next we bound each of these terms by the energy of $U$ in a neighboring black cell.
Fix an interface side $\mathcal E$ and set
\[
    \phi_B^{\mathcal E}:=\mathcal H_{\omega_B}
    \bigl(\pi_{\omega_B}^{\mathcal E}U\bigr)=U^{\mathcal E}_{\omega_B} .
\]
The restrictions of $U$ to $\omega_R$ and $\omega_B$ agree at the nodes in $\mathring{\mathcal E}$.
By Assumption~\ref{ass:tools}(ii), they therefore determine the same function
\[
    \theta:=\theta_{\mathcal E}(U|_{\omega_R})
    =\theta_{\mathcal E}(U|_{\omega_B})\ \in\ \Hhalf(\mathcal E).
\]
We apply the norm equivalence in Assumption~\ref{ass:tools}(ii) on both cells and the edge estimate in (iv) on $\omega_B$ to obtain
\begin{equation}\label{eq:step2a}
\begin{aligned}
    |\phi_R^{\mathcal E}|_{h,\omega_R}^2
    &\ \simeq\ \|\theta\|_{\Hhalf(\mathcal E)}^2
    \ \simeq\ |\phi_B^{\mathcal E}|_{h,\omega_B}^2\\
    &\ \le C\ \bigl(1+\log(H/h)\bigr)^2\bigl(H^{-2}\|U\|_{0,\omega_B}^2+|U|_{h,\omega_B}^2\bigr) .
\end{aligned}
\end{equation}
Since the discrete trace preserves edge integrals, \eqref{eq:zeromeans} gives
\[
    \frac{1}{|\Gamma_{\omega_B}|}\int_{\Gamma_{\omega_B}}U\big|_{\omega_B}\,ds
    =\langle\chi_{\omega_B},\hat u\rangle=0 .
\]
Assumption~\ref{ass:tools}(i) on $\omega_B$ with $\gamma=\Gamma_{\omega_B}$ then gives
\begin{equation}\label{eq:PFcell}
    \|U\|_{0,\omega_B}\ \le\ C\,H\,|U|_{h,\omega_B} .
\end{equation}
The zero average over \mbox{$\Gamma_{\omega_B}$} thus gives a bound for the \mbox{$L^2(\omega_B)$} term in \mbox{\eqref{eq:step2a}} that is independent of the component diameter.
Substituting \eqref{eq:PFcell} into \eqref{eq:step2a} gives
\begin{equation}\label{eq:oneside}
    |\phi_R^{\mathcal E}|_{h,\omega_R}^2
    \ \le C\ \bigl(1+\log(H/h)\bigr)^2\,|U|_{h,\omega_B}^2 .
\end{equation}
For each vertex node $p$ on $\Gamma$, Assumption~\ref{ass:tools}(iii) and \eqref{eq:PFcell} on $\omega_B(p)$ give
\begin{equation}\label{eq:onevertex}
    \hat u(p)^2=U(p)^2\le\|U\|_{L^\infty(\omega_B(p))}^2
    \ \le C\ \bigl(1+\log(H/h)\bigr)\,|U|_{h,\omega_B(p)}^2 .
\end{equation}

Finally we sum these bounds over the black cells.
Inserting \eqref{eq:oneside} and \eqref{eq:onevertex} into \eqref{eq:CRcomp-edges} gives
\begin{equation}\label{eq:CRcomp-black}
    \langle S_Ru,u\rangle
    \ \le C\,\nu_R\bigl(1+\log(H/h)\bigr)^2\Bigl(
    \sum_{\mathring{\mathcal E}\subset\Gamma}|U|_{h,\omega_B}^2
    +\!\!\!\sum_{p\in\Nh(\Gamma)\cap\mathcal V(\TH)}\!\!\!
    |U|_{h,\omega_B(p)}^2\Bigr) .
\end{equation}
Each black cell has four sides and four vertices, so it occurs at most eight times in the two sums in \eqref{eq:CRcomp-black}.
Using $\nu_\omega\ge\nu_B$ on $\Omega_B$ and \eqref{eq:SR-SB-energy}, we obtain
\begin{align}
    \sum_{\mathring{\mathcal E}\subset\Gamma}|U|_{h,\omega_B}^2
    +\!\!\!\sum_{p\in\Nh(\Gamma)\cap\mathcal V(\TH)}\!\!\!|U|_{h,\omega_B(p)}^2
    &\ \le\ C\sum_{k\in\Lambda_B}\ \sum_{\omega\subset\Omega_k}|U|_{h,\omega}^2\nonumber\\
    &\ \le\ \frac{C}{\nu_B}\sum_{k\in\Lambda_B}a_k(U,U)
    \ =\ \frac{C}{\nu_B}\,\langle S_B\hat u,\hat u\rangle .\label{eq:black-step}
\end{align}
By \eqref{eq:swap}, $u$ and $\hat u$ have the same black energy.
Combining \eqref{eq:CRcomp-black} and \eqref{eq:black-step} with $\varepsilon=\nu_R/\nu_B$ now gives
\[
    \langle S_Ru,u\rangle
    \ \le C\,\frac{\nu_R}{\nu_B}\,\bigl(1+\log(H/h)\bigr)^2\,
    \langle S_B\hat u,\hat u\rangle
    \ = C\ \varepsilon\,\bigl(1+\log(H/h)\bigr)^2\,\langle S_Bu,u\rangle ,
\]
which completes the proof of the theorem.
\end{proof}

We are now in a position to prove Theorem~\ref{thm:main}.
For the rest of this subsection, let $C$ be the constant in Theorem~\ref{thm:CRcomp} and set
\begin{equation}\label{eq:beta}
    \beta:=1+C\,\varepsilon\,\bigl(1+\log(H/h)\bigr)^2\ \ge\ 1 .
\end{equation}

\begin{proof}[Proof of Theorem~\ref{thm:main}.]
Fix $0\ne r\in V_0^{\circ}$ and define $u_S$ and $u_B$ by \eqref{eq:twosolves}.

\emph{Lower bound.}
Since $Su_S=r\ne0$ and $S$ is positive definite, $\langle Su_S,u_S\rangle>0$.
By \eqref{eq:S-split} and \eqref{eq:SR-SB-energy}, $\langle S_Bv,v\rangle\le\langle Sv,v\rangle$ for all $v\in V_\Gamma$.
Using $Su_S=S_Bu_B$, the Cauchy--Schwarz inequality for $\langle S_B\cdot,\cdot\rangle$ gives
\[
    \begin{aligned}
    \langle Su_S,u_S\rangle
    &=\langle S_Bu_B,u_S\rangle\\
    &\le\langle S_Bu_B,u_B\rangle^{1/2}\langle S_Bu_S,u_S\rangle^{1/2}\\
    &\le\langle S_Bu_B,u_B\rangle^{1/2}\langle Su_S,u_S\rangle^{1/2} .
    \end{aligned}
\]
Dividing by $\langle Su_S,u_S\rangle^{1/2}$ and squaring yields $\rho(r)\ge1$ by \eqref{eq:rho-solves}.
Hence \eqref{eq:reduction} gives $\lambda_{\min}(\Minv S)=1$.

\emph{Upper bound.}
Since $\beta\ge1$, it remains to show that $\rho(r)\le\beta$.
By Lemma~\ref{lem:TBW}, $u_B\in W$, so Theorem~\ref{thm:CRcomp} and the splitting \eqref{eq:S-split} give
\begin{equation}\label{eq:uBenergy}
    \langle Su_B,u_B\rangle
    =\langle S_Ru_B,u_B\rangle+\langle S_Bu_B,u_B\rangle
    \ \le\ \beta\,\langle S_Bu_B,u_B\rangle .
\end{equation}
Since $S_Bu_B=Su_S$, the Cauchy--Schwarz inequality for $\langle\cdot,\cdot\rangle_S$ gives
\[
    \langle S_Bu_B,u_B\rangle=\langle Su_S,u_B\rangle
    \ \le\ \langle Su_B,u_B\rangle^{1/2}\langle Su_S,u_S\rangle^{1/2} ,
\]
and \eqref{eq:uBenergy} bounds the first factor by $\beta^{1/2}\langle S_Bu_B,u_B\rangle^{1/2}$.
Since $\langle S_Bu_B,u_B\rangle>0$ by the lower bound, dividing by its square root and squaring yields $\rho(r)\le\beta$ by \eqref{eq:rho-solves}.
Hence $\lambda_{\max}(\Minv S)\le\beta$ by \eqref{eq:reduction}.

Combining the two bounds gives $\kappa(\Minv S)\le\beta$, as claimed.
\end{proof}

\subsection{Verification of the assumptions}\label{sec:examples}
The proof of Theorem~\ref{thm:main} uses the four properties in Assumption~\ref{ass:tools}.
We verify these properties for the conforming $P_1$ space and the Crouzeix--Raviart space.
Fix a coarse cell $\omega\in\TH$ with fine triangulation $\Th(\omega)$, and let $\mathcal E$ be a side of $\omega$.

The conforming $P_1$ space is
\[
    V_h^{P_1}:=\{v\in H^1_0(\Omega):\ v|_\tau\in P_1(\tau)\ \ \forall\tau\in\Th\} .
\]
Its nodes are the vertices of $\Th$, so two cells are adjacent when they share a side or a vertex.
The discrete trace is the restriction $\pi_\gamma v:=v|_\gamma$.
With $\pi_\omega^{\mathcal E}$ from \eqref{eq:trunc}, the interface function on $\mathcal E$ is
\begin{equation}\label{eq:theta-P1}
    \theta_{\mathcal E}(v):=\bigl(\pi_\omega^{\mathcal E}v\bigr)\big|_{\mathcal E} .
\end{equation}
This function is continuous and piecewise linear on $\mathcal E$.
It equals $v$ at the nodes in $\mathring{\mathcal E}$ and vanishes at the two endpoints of $\mathcal E$.

Let $m_e$ be the midpoint of an edge $e$ of $\Th$.
The Crouzeix--Raviart space is
\[
\begin{aligned}
    V_h^{\CR}:=\bigl\{v\in L^2(\Omega):\
    &v|_\tau\in P_1(\tau)\ \ \forall\tau\in\Th,\ \
    v\ \text{is continuous at every }m_e,\\
    &v(m_e)=0\ \ \text{for every edge }e\subset\partial\Omega\bigr\} .
\end{aligned}
\]
Its nodes are the edge midpoints, so two cells are adjacent if and only if they share a side.
Moreover $\Nh(\Gamma)\cap\mathcal V(\TH)=\emptyset$, so the vertex sums in the proof of Theorem~\ref{thm:CRcomp} are empty.
The discrete trace is given by $(\pi_\gamma v)|_e:=v(m_e)$ on each fine edge $e\subset\gamma$.
Since $v$ is affine along $e$ on each adjacent triangle, its integral over $e$ is $|e|v(m_e)$, so the discrete trace preserves the edge integral.
To construct $\theta_{\mathcal E}(v)$ for the CR space, we use a conforming $P_1$ function on a refined mesh.
Let $\mathcal T_{h/2}(\omega)$ be the refinement of $\Th(\omega)$ by joining the edge midpoints in each triangle.
Its conforming $P_1$ space $V_{h/2}^{P_1}(\omega)$ lies in $H^1(\omega)$.
By \eqref{eq:trunc} the function $v^{\mathcal E}_\omega$ lies in
\[
    V_h^{\mathcal E}(\omega):=\bigl\{v\in V_h^{\CR}(\omega):\
    v(m_e)=0\ \ \forall e\subset\partial\omega\setminus\mathcal E\bigr\} .
\]

\begin{definition}\label{def:ME}
The local equivalence map $\mathcal M_\omega^{\mathcal E}:V_h^{\mathcal E}(\omega)\to V_{h/2}^{P_1}(\omega)$ \cite[Def.~6.1]{MR2012} is defined by its values at the vertices $p$ of $\mathcal T_{h/2}(\omega)$.
\begin{itemize}
\item If $p$ is the midpoint of an edge of $\Th(\omega)$, then $(\mathcal M_\omega^{\mathcal E}v)(p):=v(p)$.
\item If $p$ is a vertex interior to $\omega$, then
    \[
        (\mathcal M_\omega^{\mathcal E}v)(p)
        :=\frac{1}{n_p}\sum_{\tau}(v|_\tau)(p) ,
    \]
    where the sum runs over the $n_p$ triangles $\tau\in\Th(\omega)$ containing $p$.
\item If $p$ is a vertex interior to $\mathcal E$, then
    \[
        (\mathcal M_\omega^{\mathcal E}v)(p)
        :=\frac{|p\,p_r|}{|p_l\,p_r|}\,v(p_l)
        +\frac{|p_l\,p|}{|p_l\,p_r|}\,v(p_r) ,
    \]
    where $p_l,p_r$ are the midpoints of the two mesh edges on $\mathcal E$ adjacent to $p$.
\item If $p$ is any other vertex of $\partial\omega$, then $(\mathcal M_\omega^{\mathcal E}v)(p):=0$.
\end{itemize}
\end{definition}

The function $\mathcal M_\omega^{\mathcal E}v$ vanishes on $\partial\omega\setminus\mathring{\mathcal E}$.
Moreover, $|\mathcal M_\omega^{\mathcal E}v|_{h,\omega}\simeq|v|_{h,\omega}$ for all $v\in V_h^{\mathcal E}(\omega)$ by \cite[(6.1)]{MR2012}.
Restricting the image of $v^{\mathcal E}_\omega$ under this map to $\mathcal E$ gives the CR interface function
\begin{equation}\label{eq:theta-CR}
    \theta_{\mathcal E}(v):=\bigl(\mathcal M_\omega^{\mathcal E}v^{\mathcal E}_\omega\bigr)
    \big|_{\mathcal E} .
\end{equation}
Thus $\theta_{\mathcal E}(v)$ is piecewise linear on $\mathcal E$, equals $v(m_e)$ at the midpoint of each edge $e\subset\mathcal E$ and vanishes at the two endpoints of $\mathcal E$.

For both spaces, $\theta_{\mathcal E}(v)\in H^1_0(\mathcal E)\subset\Hhalf(\mathcal E)$ depends only on the values of $v$ at $\Nh\cap\mathring{\mathcal E}$.
In particular, if two local functions agree at these nodes, they give the same $\theta_{\mathcal E}(v)$.

\begin{lemma}\label{lem:tools}
The spaces $V_h^{P_1}$ and $V_h^{\CR}$ satisfy Assumption~\ref{ass:tools} with $\theta_{\mathcal E}$ given by \eqref{eq:theta-P1} and \eqref{eq:theta-CR}, respectively.
\end{lemma}
\begin{proof}
\emph{(i)} The zero-mean estimate follows from the Poincar\'e--Friedrichs inequality for both spaces \cite{Brenner2003}.

\emph{(ii)} Write $\theta:=\theta_{\mathcal E}(v)$ and let $\tilde\theta$ be its zero extension to $\partial\omega$.
For $V_h^{P_1}$, $v^{\mathcal E}_\omega$ is the discrete harmonic extension of $\tilde\theta$.
By \cite[(4.13)]{XuZou1998} and \eqref{eq:h00-equiv},
\[
    |v^{\mathcal E}_\omega|_{h,\omega}
    \ \simeq\ |\tilde\theta|_{H^{1/2}(\partial\omega)}
    \ \simeq\ \|\theta\|_{\Hhalf(\mathcal E)} .
\]

For $V_h^{\CR}$, the function $v^{\mathcal E}_\omega$ is discrete harmonic and vanishes at the midpoints of the edges in $\partial\omega\setminus\mathcal E$.
Hence the second relation in \cite[Lem.~5.3]{Marcinkowski2005} gives
\[
    |v^{\mathcal E}_\omega|_{h,\omega}
    \ \simeq\ \bigl\|\mathcal M_\omega^{\mathcal E}v^{\mathcal E}_\omega\bigr\|_{\Hhalf(\mathcal E)}
    \ =\ \|\theta\|_{\Hhalf(\mathcal E)} .
\]

\emph{(iii)} 
For $V_h^{P_1}$, the discrete Sobolev inequality follows from \cite[Lem.~4.15]{ToselliWidlund2005}.
For $V_h^{\CR}$, it follows from \cite[Lem.~4.3]{Marcinkowski1999}.
In Theorem~\ref{thm:CRcomp}, this inequality bounds the coarse vertex terms, which are absent for CR elements.

\emph{(iv)} For $V_h^{P_1}$, this is the edge lemma \cite[Lem.~4.4]{KRW2008}.
For $V_h^{\CR}$, the corresponding estimate is the third relation in \cite[Lem.~5.3]{Marcinkowski2005}.
\end{proof}

\section[Condition-number bounds in the unresolved case]{Condition-number bounds in the unresolved case}\label{sec:varying}

\begingroup

For simplicity, in this section we consider only two-valued coefficients.
The coefficient takes the value $\nu_R$ or $\nu_B$ on each fine triangle of $\Th$, with $0<\nu_R<\nu_B$.
A cell $\omega$ is red if $\nu_\tau=\nu_R$ for every triangle $\tau\subset\omega$, and black otherwise.
Thus a black cell may contain both values (see Figure~\ref{fig:epsG}).
The connected components of each color, the coarse space and the preconditioner are defined as before, with $\nu_\tau$ used in the bilinear forms $a_k$.

\begin{figure}[!ht]
\centering
\includegraphics[width=0.50\textwidth]{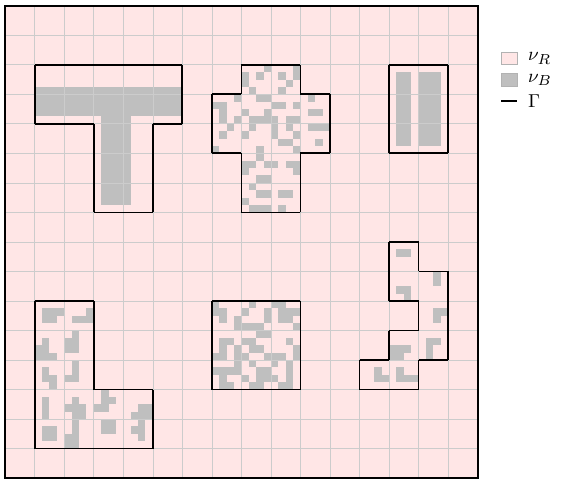}
\caption[A two-valued coefficient varying within coarse cells]{Both coefficient values $\nu_R$ and $\nu_B$ occur within individual black coarse cells ($H=1/16$, $H/h=4$).
The thick interior lines mark the red--black interface $\Gamma$}\label{fig:epsG}
\end{figure}
\FloatBarrier

We note that the arguments in Sect.~\ref{sec:reduction} use only general properties of the energy forms, so they also apply in the unresolved case.
The coefficient bounds enter the analysis through the energy comparison in Theorem~\ref{thm:CRcomp}.
It therefore suffices to extend this comparison.

\begin{theorem}\label{thm:varying}
Let Assumption~\ref{ass:tools} be satisfied.
Then for every $u\in W$, it holds
\begin{equation}\label{eq:CR-comparison-v}
    \langle S_Ru,u\rangle\ \le C\,
    \bigl(1+\log(H/h)\bigr)^2\,\langle S_Bu,u\rangle,
\end{equation}
where the constant $C$ is independent of $\nu_R$ and $\nu_B$.
\end{theorem}
\begin{proof}
The proof of Theorem~\ref{thm:CRcomp} involves the coefficient only in \eqref{eq:red-step} and \eqref{eq:black-step}.
Take $\hat u=u-z$ and $U=\mathcal H\hat u$ as in that proof.
Since $\nu=\nu_R$ on the red cells, the red energy estimate \eqref{eq:CRcomp-black} has the factor $\nu_R$.
Hence
{
\[
\begin{aligned}
    \langle S_Ru,u\rangle
    &\ \le C\,\nu_R\bigl(1+\log(H/h)\bigr)^2
    \sum_{\omega\in\TG}|U|_{h,\omega}^2\\
    &\ \le C\,\nu_R\,\frac{1}{\nu_R}\,
    \bigl(1+\log(H/h)\bigr)^2\,\langle S_B\hat u,\hat u\rangle\\
    &\ \le C\,\bigl(1+\log(H/h)\bigr)^2\,\langle S_Bu,u\rangle .
\end{aligned}
\]
}
In the second inequality, $\nu\ge\nu_R$ on the black cells gives the factor $1/\nu_R$.
The last inequality follows from \eqref{eq:swap}.
Thus the factors $\nu_R$ and $1/\nu_R$ cancel.
\end{proof}

Repeating the proof of Theorem~\ref{thm:main} with Theorem~\ref{thm:varying} in place of Theorem~\ref{thm:CRcomp} yields
\begin{equation}\label{eq:kappa-v}
    \kappa(\Minv S)\ \le\ C\,\bigl(1+\log(H/h)\bigr)^2 .
\end{equation}

The bound \eqref{eq:kappa-v} is independent of the contrast $\nu_B/\nu_R$, the number of black components and their shapes and diameters.
Thus, for fixed $H/h$, the condition number remains bounded as the contrast increases.
Unlike the bound for resolved coefficients in \eqref{eq:kappa}, this bound does not tend to one as the contrast increases.
This is because the coefficient may also take the value $\nu_R$ inside a black cell, so the lower bound used in \eqref{eq:black-step} is $\nu_R$ rather than $\nu_B$.
As with many other domain decomposition methods~\cite{GrahamLechnerScheichl2007,PechsteinScheichl2011}, the bound here is robust with respect to the coefficient contrast.

\begin{remark}\label{rem:interface}
In fact, the coefficient ratio in the energy estimate depends only on the values of $\nu$ in coarse cells along $\Gamma$.
More precisely, \eqref{eq:red-step} uses an upper bound for $\nu$ on red coarse cells whose boundaries contain a node of $\Nh(\Gamma)$,
while \eqref{eq:black-step} uses a lower bound on black interface cells $\omega\in\TG$.
Here $\nu=\nu_R$ on red cells and $\nu\ge\nu_R$ on black interface cells, giving the ratio $\nu_R/\nu_R=1$.
\end{remark}
\endgroup

\section{Numerical experiments}\label{sec:numerics}

In this section, we conduct numerical experiments to verify the condition-number bounds.
We first consider the resolved case in Sects.~\ref{sec:num-log}--\ref{sec:num-HB}
and then the unresolved case in Sect.~\ref{sec:num-varying}.

Throughout, $\Omega=(0,1)^2$ and $f(x,y)=-2(x^2+y^2-x-y)$.
We subdivide each coarse cell in $\TH$ into $(H/h)^2$ squares and then split each square into two triangles along its southwest--northeast diagonal.
Unless stated otherwise, we let $H=1/16$.
We use a relative residual tolerance of $10^{-8}$ for both conjugate gradient (CG) and preconditioned conjugate gradient (PCG).
The condition number $\kappa$ is computed using the Lanczos method applied to $\Minv S-I$ with respect to the $S$-inner product.
This formulation resolves $\kappa-1$ even when $\kappa$ is close to one.

\begin{figure}[!ht]
\centering
\includegraphics[width=0.60\textwidth]{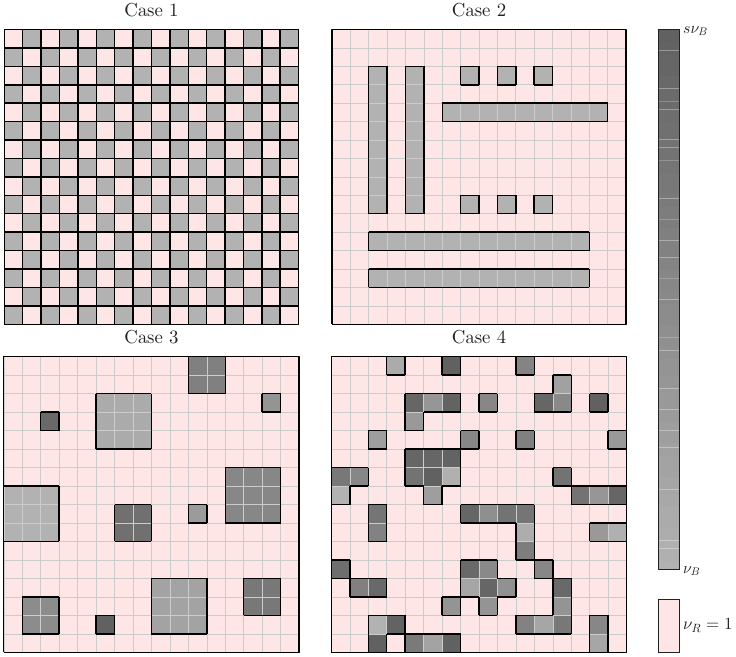}
\caption[Coefficient distributions in Cases~1--4.
The thick line marks the interface $\Gamma$]
{Coefficient distributions in Cases~1--4.
The thick line marks the interface $\Gamma$}\label{fig:num-cases}
\end{figure}

In Sects.~\ref{sec:num-log} and~\ref{sec:num-contrast} we use a uniform $16\times16$ coarse mesh.
Given a red--black coloring of these cells, we set
\begin{equation}\label{eq:num-nu}
    \nu_\omega=
    \begin{cases}
        \nu_R & \text{if $\omega$ is red},\\
        \nu_B\,s^{t_\omega} & \text{if $\omega$ is black},
    \end{cases}
\end{equation}
with $s\ge1$ and $t_\omega\in[0,1]$.
The coefficient value on each black cell is thus at least $\nu_B$, and $\varepsilon=\nu_R/\nu_B$.
Figure~\ref{fig:num-cases} shows the four cases, Case~1 being the checkerboard.
In Cases~1 and~2, every exponent $t_\omega$ is zero, so that $\nu$ takes only two values.
In Cases~3 and~4, the coefficient values on the black cells range from $\nu_B$ to $s\nu_B$.
Case~3 uses one value per black inclusion and Case~4 uses one random value per black cell.

\FloatBarrier

Table~\ref{tab:num-cases} shows that the number of black components can differ between the two discretizations.
For conforming $P_1$ elements, two black cells are adjacent if they share a side or a vertex, whereas for CR elements they must share a side.
The number of black components can therefore differ between the two spaces, whereas $\dim V_0=\#\TG$ is the number of black interface cells and is the same for both (\mbox{Table~\ref{tab:num-cases}}).
The checkerboard is the extreme case, with one black component for $P_1$ elements and $128$ for CR elements.

\begin{table}[!ht]
\caption[Dimension of $V_0$ and number of black components in Cases~1--4]{Dimension of $V_0$ and number of black components in Cases~1--4}\label{tab:num-cases}%
\begin{tabular}{cccc}
\toprule
\multirow{2}{*}{\makebox[0.11\linewidth]{Case}} & \multirow{2}{*}{\makebox[0.15\linewidth]{$\dim V_0$}} & \multicolumn{2}{c}{Number of black components}\\
\cmidrule(lr){3-4}
& & \makebox[0.18\linewidth]{$P_1$} & \makebox[0.18\linewidth]{CR}\\
\midrule
1 & 128 & 1  & 128\\
2 & 55  & 11 & 11\\
3 & 51  & 12 & 12\\
4 & 62  & 20 & 27\\
\botrule
\end{tabular}
\end{table}
\FloatBarrier

\subsection{Dependence on \texorpdfstring{$H/h$}{H/h}}\label{sec:num-log}

This subsection tests how the condition number depends on $H/h$.
We take $\nu_R=1$, $\nu_B=2$ and $s=10^2$ for the coefficient \eqref{eq:num-nu} as displayed in Fig.~\ref{fig:num-cases}.
We fix $H=1/16$ and decrease $h$ from $1/32$ to $1/512$.
Table~\ref{tab:num-log} shows that as $H/h$ increases from $2$ to $32$, the CG iteration counts grow much faster than those of PCG in all four cases.
On the finest mesh, PCG requires $10$--$26$ iterations, compared with $175$--$1794$ for CG.

\begin{table}[!ht]
\caption[Iteration counts and $\kappa$ for varying $H/h$]{Iteration counts and $\kappa$ for varying $H/h$}\label{tab:num-log}%
\begin{tabular}{@{}cccccccc@{}}
\toprule%
\multirow{2}{*}[-2.4pt]{Case} & \multirow{2}{*}[-2.4pt]{$h$} & \multicolumn{3}{c}{conforming $P_1$}
& \multicolumn{3}{c}{Crouzeix--Raviart}\\\cmidrule{3-5}\cmidrule{6-8}%
& & CG & PCG & $\kappa$ & CG & PCG & $\kappa$\\
\midrule
\multirow{5}{*}{1} & 1/32 & 51 & 8 & 1.5625 & 47 & 12 & 2.4916\\
& 1/64 & 80 & 10 & 1.8053 & 62 & 16 & 3.5820\\
& 1/128 & 117 & 12 & 2.1640 & 87 & 19 & 5.0030\\
& 1/256 & 168 & 14 & 2.6033 & 123 & 24 & 6.7389\\
& 1/512 & 240 & 16 & 3.1212 & 175 & 26 & 8.7869\\
\midrule
\multirow{5}{*}{2} & 1/32 & 68 & 13 & 2.5083 & 53 & 10 & 1.8149\\
& 1/64 & 96 & 13 & 2.4749 & 72 & 11 & 1.9510\\
& 1/128 & 136 & 13 & 2.4746 & 100 & 12 & 2.0809\\
& 1/256 & 193 & 13 & 2.4780 & 141 & 12 & 2.1761\\
& 1/512 & 275 & 14 & 2.4812 & 199 & 13 & 2.2440\\
\midrule
\multirow{5}{*}{3} & 1/32 & 232 & 10 & 1.8024 & 207 & 9 & 1.5621\\
& 1/64 & 405 & 10 & 1.9891 & 326 & 9 & 1.6509\\
& 1/128 & 657 & 11 & 2.1213 & 511 & 9 & 1.7525\\
& 1/256 & 1033 & 11 & 2.2124 & 781 & 10 & 1.8517\\
& 1/512 & 1564 & 11 & 2.2762 & 1159 & 10 & 1.9410\\
\midrule
\multirow{5}{*}{4} & 1/32 & 318 & 10 & 1.7401 & 335 & 9 & 1.5507\\
& 1/64 & 545 & 11 & 1.9343 & 489 & 9 & 1.6254\\
& 1/128 & 835 & 11 & 2.0842 & 695 & 10 & 1.7222\\
& 1/256 & 1227 & 12 & 2.1868 & 992 & 10 & 1.8223\\
& 1/512 & 1794 & 12 & 2.2581 & 1420 & 11 & 1.9146\\
\botrule
\end{tabular}
\end{table}
\FloatBarrier

\begin{figure}[!ht]
\centering
\includegraphics[width=0.92\linewidth]{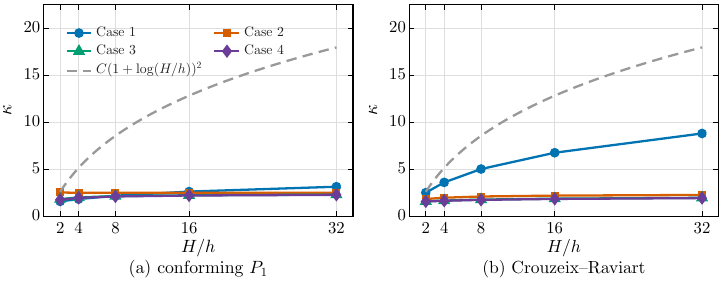}
\caption[Condition number $\kappa$ against $H/h$.
The gray dashed curve represents $0.9(1+\log(H/h))^2$]
{Condition number $\kappa$ against $H/h$.
The gray dashed curve represents $0.9(1+\log(H/h))^2$}\label{fig:num-log}
\end{figure}

Figure~\ref{fig:num-log} shows that the condition number grows slowly as $H/h$ increases.
All eight curves lie below the dashed reference curve, which illustrates the quasi-optimal growth rate in Theorem~\ref{thm:main}.

\FloatBarrier

\subsection[Dependence on \texorpdfstring{$\nu_B/\nu_R$}{nuB/nuR}]{Dependence on \texorpdfstring{ $\nu_B/\nu_R$}{nuB/nuR}}\label{sec:num-contrast}

We fix $H=1/16$ and $H/h=4$, taking $\nu_R=1$ and $s=10^2$ in \eqref{eq:num-nu}.
For each fixed partition, we vary $\nu_B$ from $2$ to $10^6$.
In Cases~3 and~4 the total coefficient contrast is therefore $100\,\nu_B/\nu_R$.

\begin{table}[!ht]
\fontsize{7bp}{8.5bp}\selectfont\setlength{\tabcolsep}{1.5pt}%
\caption[Iteration counts and $(\kappa-1)/\varepsilon$ for varying $\nu_B/\nu_R$]{Iteration counts and $(\kappa-1)/\varepsilon$ for varying $\nu_B/\nu_R$}\label{tab:num-contrast}%
\begin{tabular*}{\textwidth}{@{\extracolsep\fill}ccccccccccccc}
\toprule%
\multirow{2}{*}[-2.4pt]{$\nu_B/\nu_R$} & \multicolumn{3}{c}{Case 1} & \multicolumn{3}{c}{Case 2}
& \multicolumn{3}{c}{Case 3} & \multicolumn{3}{c}{Case 4}\\\cmidrule(lr){2-4}\cmidrule(lr){5-7}\cmidrule(lr){8-10}\cmidrule(lr){11-13}%
& CG & PCG & $(\kappa{-}1)/\varepsilon$ & CG & PCG & $(\kappa{-}1)/\varepsilon$ & CG & PCG & $(\kappa{-}1)/\varepsilon$ & CG & PCG & $(\kappa{-}1)/\varepsilon$\\
\midrule
\multicolumn{13}{c}{conforming $P_1$}\\
\midrule
2 & 80 & 10 & 1.6105 & 96 & 13 & 2.9498 & 405 & 10 & 1.9783 & 545 & 11 & 1.8686\\
$10^{1}$ & 93 & 6 & 1.6111 & 145 & 8 & 2.9588 & 584 & 6 & 2.0482 & 849 & 7 & 1.9527\\
$10^{2}$ & 102 & 4 & 1.6118 & 219 & 4 & 2.9633 & 789 & 4 & 2.0799 & 1186 & 4 & 1.9906\\
$10^{3}$ & 103 & 3 & 1.6119 & 341 & 3 & 2.9639 & 983 & 3 & 2.0838 & 1516 & 3 & 1.9952\\
$10^{4}$ & 103 & 2 & 1.6119 & 395 & 3 & 2.9640 & 1147 & 2 & 2.0841 & 1884 & 2 & 1.9957\\
$10^{5}$ & 103 & 2 & 1.6119 & 484 & 2 & 2.9640 & 1369 & 2 & 2.0842 & 2269 & 2 & 1.9957\\
$10^{6}$ & 103 & 2 & 1.6119 & 546 & 2 & 2.9640 & 1649 & 2 & 2.0842 & 2713 & 2 & 1.9957\\
\midrule
\multicolumn{13}{c}{Crouzeix--Raviart}\\
\midrule
2 & 62 & 16 & 5.1639 & 72 & 11 & 1.9021 & 326 & 9 & 1.3018 & 489 & 9 & 1.2509\\
$10^{1}$ & 89 & 9 & 5.1643 & 112 & 7 & 1.9165 & 470 & 6 & 1.3202 & 793 & 6 & 1.2735\\
$10^{2}$ & 125 & 5 & 5.1648 & 166 & 4 & 1.9392 & 652 & 4 & 1.3286 & 1263 & 4 & 1.2829\\
$10^{3}$ & 157 & 3 & 5.1649 & 256 & 3 & 1.9445 & 811 & 3 & 1.3296 & 1625 & 3 & 1.2840\\
$10^{4}$ & 179 & 3 & 5.1649 & 295 & 2 & 1.9451 & 961 & 2 & 1.3297 & 2152 & 2 & 1.2841\\
$10^{5}$ & 198 & 2 & 5.1649 & 359 & 2 & 1.9451 & 1134 & 2 & 1.3297 & 2640 & 2 & 1.2841\\
$10^{6}$ & 217 & 2 & 5.1649 & 420 & 2 & 1.9452 & 1355 & 2 & 1.3297 & 2942 & 2 & 1.2841\\
\botrule
\end{tabular*}
\end{table}
\FloatBarrier

\begin{figure}[!ht]
\centering
\includegraphics[width=0.92\linewidth]{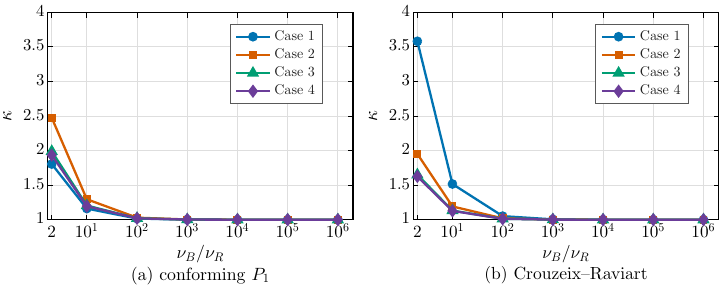}
\caption[Condition number $\kappa$ against $\nu_B/\nu_R$]{Condition number $\kappa$ against $\nu_B/\nu_R$}\label{fig:num-contrast}
\end{figure}

Table~\ref{tab:num-contrast} shows that PCG takes $9$--$16$ iterations at $\nu_B/\nu_R=2$.
At $\nu_B/\nu_R=10^6$, PCG requires only two iterations in all eight tests, compared with $103$--$2942$ for CG.
The $(\kappa-1)/\varepsilon$ columns of Table~\ref{tab:num-contrast} show that this ratio becomes nearly constant as $\nu_B/\nu_R$ increases.
Thus $\kappa-1$ is approximately proportional to $\varepsilon$ in all four cases.
Figure~\ref{fig:num-contrast} shows that the condition number approaches one as $\nu_B/\nu_R$ increases.

\FloatBarrier

\subsection{Scalability}\label{sec:num-scal}

\begin{figure}[!ht]
\centering
\includegraphics[width=1\linewidth]{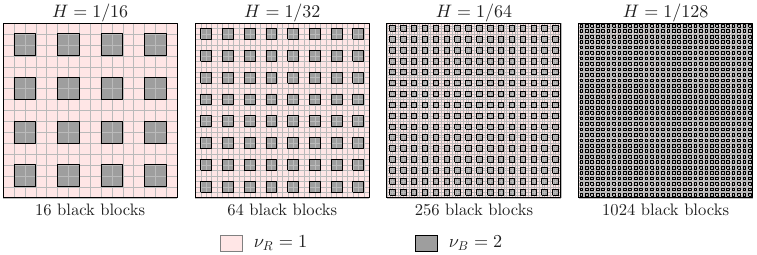}
\caption[Periodic coefficient distributions for the scalability test]{Periodic coefficient distributions for the scalability test}\label{fig:num-periodic}
\end{figure}

This subsection tests scalability as the number of black components increases.
We use a periodic distribution of black blocks.
Each block consists of $2\times2$ coarse cells and is centered within a periodic unit consisting of $4\times4$ coarse cells.
Starting with $16$ blocks on the $16\times16$ coarse mesh, we repeat the whole pattern twice in each coordinate direction whenever $H$ is halved.
The number of black components thus grows from $16$ to $1024$, while each block has side length $2H$ (Figure~\ref{fig:num-periodic}).
We fix $H/h=4$, $\nu_R=1$ and $\nu_B=2$, so that $\varepsilon=1/2$.

As shown in Table~\ref{tab:num-scal}, PCG requires only $9$--$10$ iterations for conforming $P_1$ elements and $8$ for CR elements across all four meshes.
In contrast, the CG iteration counts increase from $39$ to $258$ and from $29$ to $195$, respectively.
As $H$ decreases from $1/16$ to $1/128$, the condition number remains essentially unchanged for both discretizations.
These numerical results confirm the scalability of the preconditioner.

\begin{table}[!ht]
\caption[Iteration counts and condition numbers for the distributions in Fig.~\ref{fig:num-periodic}]{Iteration counts and condition numbers for the distributions in Fig.~\ref{fig:num-periodic}}\label{tab:num-scal}%
\begin{tabular}{@{}ccccccccc@{}}
\toprule%
\multirow{2}{*}[-2.4pt]{$H$} & \multirow{2}{*}[-2.4pt]{Black components} & \multirow{2}{*}[-2.4pt]{$\dim V_0$}
& \multicolumn{3}{c}{conforming $P_1$} & \multicolumn{3}{c}{Crouzeix--Raviart}\\\cmidrule{4-6}\cmidrule{7-9}%
& & & CG & PCG & $\kappa$ & CG & PCG & $\kappa$\\
\midrule
1/16 & 16 & 64 & 39 & 9 & 2.1067 & 29 & 8 & 1.7110\\
1/32 & 64 & 256 & 73 & 10 & 2.1067 & 55 & 8 & 1.7110\\
1/64 & 256 & 1024 & 133 & 10 & 2.1067 & 99 & 8 & 1.7110\\
1/128 & 1024 & 4096 & 258 & 10 & 2.1067 & 195 & 8 & 1.7110\\
\botrule
\end{tabular}
\end{table}
\FloatBarrier

\subsection[Varying the diameter of a black component]{Varying the diameter of a black component}\label{sec:num-HB}
\begingroup

We consider a single floating black bar of width $2H$ and length $H_B$.
Its diameter is comparable to $H_B$.
The coefficient is $2$ in the bar and $1$ elsewhere.
We fix $H=1/32$ and $H/h=4$ and increase $H_B/H$ from $4$ to $28$ (Figure~\ref{fig:num-HB-setup}).

\begin{figure}[!ht]
\centering
\begin{minipage}[c]{0.49\linewidth}
\centering
\includegraphics[width=\linewidth]{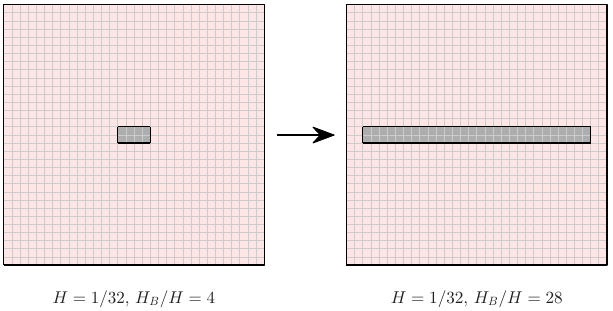}
\caption[Floating black bar of length $4H$ or $28H$]{Floating black bar of length $4H$ and $28H$}\label{fig:num-HB-setup}
\end{minipage}\hfill
\begin{minipage}[c]{0.48\linewidth}
\centering
\fontsize{8bp}{9.5bp}\selectfont\setlength{\tabcolsep}{4pt}%
\captionof{table}[PCG iteration counts and $\kappa$ versus bar length $H_B/H$]{PCG iteration counts and $\kappa$ versus bar length $H_B/H$}\label{tab:num-HB}%
\begin{tabular}{@{}ccccc@{}}
\toprule
\multirow{2}{*}{$H_B/H$} & \multicolumn{2}{c}{conforming $P_1$} & \multicolumn{2}{c}{Crouzeix--Raviart}\\
\cmidrule(lr){2-3}\cmidrule(lr){4-5}
& PCG & $\kappa$ & PCG & $\kappa$\\
\midrule
4 & 6 & 2.0320 & 6 & 1.6702\\
8 & 6 & 2.0298 & 6 & 1.6695\\
12 & 6 & 2.0298 & 6 & 1.6695\\
16 & 6 & 2.0298 & 6 & 1.6695\\
20 & 6 & 2.0298 & 6 & 1.6695\\
24 & 6 & 2.0298 & 6 & 1.6695\\
28 & 6 & 2.0302 & 6 & 1.6697\\
\botrule
\end{tabular}
\end{minipage}
\end{figure}
\FloatBarrier

As shown in Table~\ref{tab:num-HB}, the condition number stays close to $2.03$ for conforming $P_1$ elements and $1.67$ for CR elements.
PCG takes six iterations for both discretizations at every bar length tested.
The coarse space uses interface averages on individual black cells, so the bound in Theorem~\ref{thm:main} is independent of the diameter of the black component.

\endgroup

\subsection[Unresolved coefficients]{Unresolved coefficients}\label{sec:num-varying}
\begingroup
\setlength{\intextsep}{8pt plus 2pt minus 1pt}
As in Sect.~\ref{sec:varying}, we consider unresolved coefficients.
The coefficient takes the value $\nu_R=1$ or $\nu_B$ on each fine triangle of $\Th$, with $H=1/16$ and $h=1/128$.
A coarse cell is black if it contains at least one fine triangle on which $\nu=\nu_B$.
Figure~\ref{fig:num-varying} shows the six distributions.

\begin{figure}[!ht]
\centering
\includegraphics[width=0.80\linewidth]{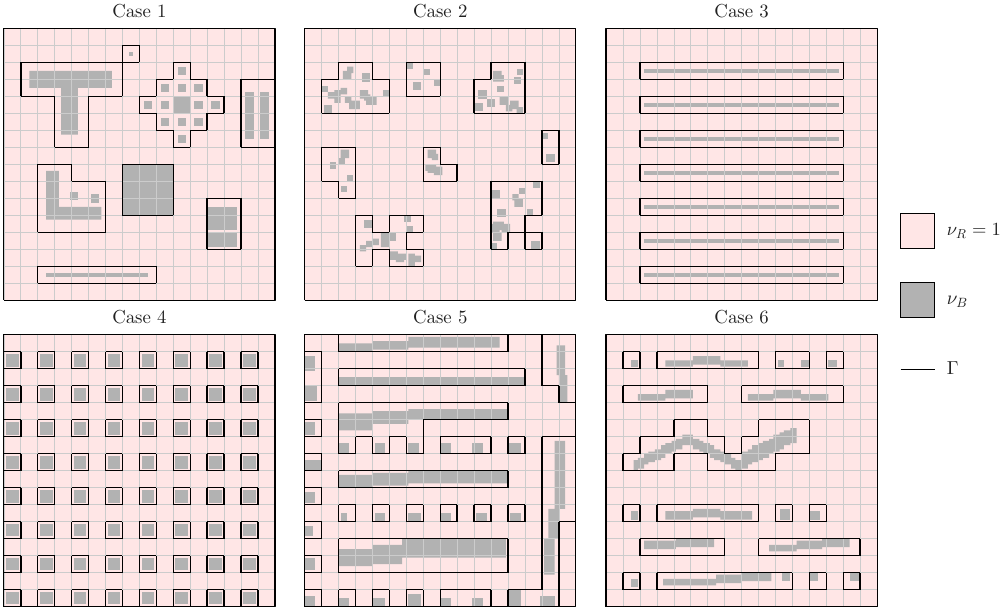}
\caption[Six unresolved coefficient distributions]{Six unresolved coefficient distributions}\label{fig:num-varying}
\end{figure}

Table~\ref{tab:num-varying} shows that PCG requires $13$--$18$ iterations for coefficient contrasts ranging from $2$ to $10^6$.
For both discretizations, the condition number remains below four in all six cases.
The preconditioner is robust, as guaranteed by \eqref{eq:kappa-v}, but increasing the contrast does not accelerate PCG convergence in these tests.

\begin{table}[!ht]
\fontsize{7bp}{8.5bp}\selectfont\setlength{\tabcolsep}{1.5pt}%
\caption[PCG iteration counts and $\kappa$ for the six distributions in Fig.~\ref{fig:num-varying}]{PCG iteration counts and $\kappa$ for the six distributions in Fig.~\ref{fig:num-varying}}\label{tab:num-varying}%
\begin{tabular*}{\textwidth}{@{\extracolsep\fill}ccccccccccccc}
\toprule%
\multirow{2}{*}[-2.4pt]{$\nu_B/\nu_R$} & \multicolumn{2}{c}{Case 1} & \multicolumn{2}{c}{Case 2} & \multicolumn{2}{c}{Case 3} & \multicolumn{2}{c}{Case 4} & \multicolumn{2}{c}{Case 5} & \multicolumn{2}{c}{Case 6}\\\cmidrule(lr){2-3}\cmidrule(lr){4-5}\cmidrule(lr){6-7}\cmidrule(lr){8-9}\cmidrule(lr){10-11}\cmidrule(lr){12-13}%
& PCG & $\kappa$ & PCG & $\kappa$ & PCG & $\kappa$ & PCG & $\kappa$ & PCG & $\kappa$ & PCG & $\kappa$\\
\midrule
\multicolumn{13}{c}{conforming $P_1$}\\
\midrule
2 & 16 & 3.7043 & 16 & 3.7172 & 16 & 3.9063 & 16 & 3.8005 & 18 & 3.9324 & 18 & 3.9235\\
$10^{1}$ & 17 & 3.6888 & 17 & 3.6894 & 16 & 3.8491 & 15 & 3.4641 & 18 & 3.8923 & 18 & 3.8984\\
$10^{2}$ & 18 & 3.6833 & 18 & 3.6847 & 16 & 3.8342 & 15 & 3.3962 & 18 & 3.8840 & 18 & 3.8920\\
$10^{3}$ & 17 & 3.6827 & 17 & 3.6843 & 16 & 3.8352 & 15 & 3.3894 & 18 & 3.8838 & 18 & 3.8913\\
$10^{4}$ & 17 & 3.6826 & 17 & 3.6843 & 16 & 3.8355 & 15 & 3.3887 & 18 & 3.8838 & 18 & 3.8912\\
$10^{5}$ & 17 & 3.6826 & 17 & 3.6843 & 16 & 3.8355 & 15 & 3.3887 & 18 & 3.8838 & 18 & 3.8912\\
$10^{6}$ & 17 & 3.6826 & 17 & 3.6843 & 16 & 3.8355 & 15 & 3.3887 & 18 & 3.8838 & 18 & 3.8912\\
\midrule
\multicolumn{13}{c}{Crouzeix--Raviart}\\
\midrule
2 & 16 & 3.7764 & 15 & 3.9431 & 14 & 3.1110 & 14 & 2.9404 & 16 & 3.1615 & 16 & 3.1758\\
$10^{1}$ & 16 & 3.7205 & 16 & 3.8477 & 14 & 3.0522 & 13 & 2.5599 & 16 & 3.1188 & 16 & 3.1648\\
$10^{2}$ & 16 & 3.6864 & 16 & 3.8239 & 14 & 3.0409 & 13 & 2.5001 & 16 & 3.1081 & 16 & 3.1610\\
$10^{3}$ & 15 & 3.6804 & 16 & 3.8213 & 14 & 3.0425 & 13 & 2.4949 & 16 & 3.1072 & 16 & 3.1606\\
$10^{4}$ & 15 & 3.6798 & 16 & 3.8210 & 14 & 3.0428 & 13 & 2.4944 & 16 & 3.1071 & 16 & 3.1605\\
$10^{5}$ & 15 & 3.6797 & 16 & 3.8210 & 14 & 3.0428 & 13 & 2.4944 & 15 & 3.1071 & 16 & 3.1605\\
$10^{6}$ & 15 & 3.6797 & 16 & 3.8210 & 14 & 3.0428 & 13 & 2.4944 & 15 & 3.1071 & 16 & 3.1605\\
\botrule
\end{tabular*}
\end{table}
\FloatBarrier

\endgroup

\section{Conclusion}\label{sec:conclusion}

We have developed a two-level Dirichlet--Neumann preconditioner with a unified analysis
for conforming $P_1$ and Crouzeix--Raviart discretizations of elliptic problems with highly discontinuous coefficients.
We construct a novel coarse space and prove condition-number bounds independent of the number of black components and their shape and diameters, without requiring local eigenvalue problems.
The theory extends convergence accelerated by increasing the coefficient contrast beyond checkerboard configurations to arbitrary red--black arrangements:
for resolved coefficients and fixed $H/h$, the condition number approaches one as $\nu_R/\nu_B$ tends to zero.
For unresolved two-valued coefficients, the same construction retains contrast robustness, although acceleration is no longer guaranteed.
Future work will investigate extensions to three dimensions and also robust inexact local solves and multilevel coarse corrections,
to preserve the favorable convergence properties while achieving computational scalability.

\backmatter

\bibliography{sn-bibliography}

\end{document}